\documentclass[12pt,a4paper]{article}

\usepackage[margin=1in]{geometry}
\usepackage{lmodern}
\usepackage{microtype}
\usepackage{amsmath,amssymb,amsthm,mathtools}
\usepackage{enumerate}
\usepackage{tikz}
\usepackage{float}
\usepackage[labelsep=period]{caption}
\definecolor{figureaccent}{RGB}{162,44,50}
\usepackage[colorlinks=true,linkcolor=blue,citecolor=blue,urlcolor=blue]{hyperref}

\newtheoremstyle{jctb}%
  {8pt}{8pt}%
  {\itshape}{}%
  {\bfseries}{.}%
  {0.5em}%
  {\thmname{#1}\thmnumber{ #2}\thmnote{ \normalfont#3}}

\theoremstyle{jctb}
\newtheorem{theorem}{Theorem}[section]
\newtheorem{lemma}[theorem]{Lemma}
\newtheorem{corollary}[theorem]{Corollary}
\newtheorem{conjecture}[theorem]{Conjecture}
\newtheorem{problem}[theorem]{Problem}
\theoremstyle{definition}
\newtheorem*{remark}{Remark}

\title{The Maximum Size of Simple Solid Bricks}
\author{Tong Zhang, Wei Li$$\\[0.6em]
\normalsize School of Mathematics and Statistics,\\[0.35em]
\normalsize Northwestern Polytechnical University, Xi'an, Shaanxi, 710129,
P.~R.~China.}
\date{}

\begin{document}

\maketitle

\begin{abstract}
A brick is a nonbipartite matching covered graph in which every tight cut is trivial, and a brick is solid if every separating cut is tight. Solid bricks form an important subclass of
matching covered graphs and play a central role in structural graph theory. While it is known that every simple planar solid brick is an odd wheel, the structural properties of general solid bricks remain open. Specifically, Murty conjectured that there exists a constant \(k\) such that every simple solid brick on \(n\) vertices has at most \(kn\) edges. Moreover, motivated by the fact that no odd wheel is 4-connected, Lucchesi and Murty asked whether there exists a 4-connected solid brick. In this paper, we resolve these questions. We prove Murty's conjecture by showing that, for every even \(n \geq 4\), the maximum number of edges in a simple solid brick on \(n\) vertices is \(2n - 2\), and this bound is tight. Furthermore, we show that no solid brick is 4-connected, and every simple solid brick has at least four vertices of degree three.
\end{abstract}


\section{Introduction}\label{sec:intro}

The graphs in this paper are finite and have no loops; they may have multiple edges. For a graph $G$, write $V = V(G)$ and $E = E(G)$ for its vertex and edge sets. The \emph{order} of $G$ is $|V|$, and its \emph{size} is $|E|$. The \emph{underlying simple graph} of $G$ is obtained from $G$ by deleting all but one edge between each pair of adjacent vertices. The \emph{neighbour set} $N_G(v)$ of a vertex $v$ consists of the vertices adjacent to $v$. For $X \subseteq V$, the \emph{neighbour set} $N_G(X)$ consists of the vertices in $V - X$ adjacent to a vertex of $X$. The \emph{degree} of $v$ in $G$, denoted by $d_G(v)$, is the number of edges incident with $v$. The maximum degree of $G$ is denoted by $\Delta(G)$. A vertex of degree three is \emph{cubic}. An \emph{$ab$-path} is a path with endvertices $a$ and $b$. The subgraph of $G$ induced by $X$, denoted by $G[X]$, has vertex set $X$ and contains precisely those edges of $G$ with both endvertices in $X$. For nonempty $X$, write $G/X$ for the graph obtained by contracting $X$ to one vertex, deleting the resulting loops and retaining multiple edges. A set $X \subseteq V$ is \emph{stable} if no edge has both endvertices in $X$. A graph is \emph{bipartite} if its vertex set can be partitioned into two stable sets. A \emph{matching} $M$ in $G$ is a subset of $E$ in which no two edges have a common endvertex. It is \emph{perfect} if each vertex of $G$ is incident with precisely one edge of $M$. For sets $X, Y$, their \emph{symmetric difference} is $X \triangle Y = (X \setminus Y) \cup (Y \setminus X)$. A connected graph $G$ of order at least two is \emph{matching covered} if every edge of $G$ belongs to a perfect matching of $G$. A graph $G$ is \emph{factor-critical} if $G - y$ has a perfect matching for every $y \in V(G)$. A graph $G$ of order at least two is \emph{bicritical} if $G - u - v$ has a perfect matching for any two distinct vertices $u, v$.

A \emph{vertex cut} of $G$ is a set $S \subseteq V(G)$ such that $G - S$ is disconnected. If $G$ has a vertex cut, its \emph{connectivity} $\kappa(G)$ is the minimum cardinality of a vertex cut of $G$; otherwise, set $\kappa(G) = |V(G)| - 1$. A graph is \emph{$k$-connected} if $\kappa(G) \ge k$. For a graph $G$ with a perfect matching, a \emph{barrier} of $G$ is a set $B \subseteq V(G)$ such that $G - B$ has exactly $|B|$ odd components. It is \emph{nontrivial} if $|B| \ge 2$. For a nonempty proper subset $X$ of $V = V(G)$, let $\overline{X} = V - X$. The edges with exactly one endvertex in $X$ form the \emph{edge cut} $\partial(X)$, or simply the \emph{cut} associated with $X$. We write $\partial_G(X)$ when the graph needs to be specified. If $G$ is connected, $X$ and $\overline{X}$ are the \emph{shores} of $C = \partial(X)$. The cut is \emph{trivial} if either shore has just one vertex, and \emph{nontrivial} otherwise. The graphs $G/X$ and $G/\overline{X}$ are the two \emph{$C$-contractions} of $G$. A cut $C$ of a matching covered graph $G$ is a \emph{separating cut} if both $C$-contractions are matching covered. It is a \emph{tight cut} if $|M \cap C| = 1$ for each perfect matching $M$ of $G$. A matching covered graph is \emph{solid} if each of its separating cuts is tight. A matching covered graph with no nontrivial tight cut is a \emph{brick} if it is nonbipartite and a \emph{brace} if it is bipartite. Repeatedly replacing a matching covered graph by its two contractions at a nontrivial tight cut until no nontrivial tight cut remains yields a list of bricks and braces, called a \emph{tight cut decomposition} of the graph. A brick is \emph{minimal} if deleting any edge leaves a graph that is not a brick. An edge $e$ of a matching covered graph $G$ is \emph{removable} if $G - e$ is matching covered. A removable edge $e$ is \emph{$b$-invariant} if $G - e$ and $G$ have the same number of bricks in their tight cut decompositions. In a matching covered graph of order at least four, \emph{bicontracting} a vertex of degree two means contracting it together with its two distinct neighbours to a single vertex. The \emph{retract} of a matching covered graph $G$ is obtained by bicontracting vertices of degree two until the graph has order two or has no vertex of degree two. A removable edge $e$ of a brick $G$ is \emph{thin} if the retract of $G - e$ is a brick.

In 1987, Lov\'asz conjectured that, apart from $K_4$, the triangular prism and the Petersen graph, every brick has a $b$-invariant edge \cite{Lovasz1987}. Carvalho, Lucchesi and Murty introduced and made use of solid bricks to prove this conjecture. They proved that the conjecture is ture for solid bricks and showed that a matching covered graph is solid if and only if every brick in its tight cut decomposition is solid \cite{CLM2002I}. Thus, recognizing solid matching covered graphs reduces to recognizing solid bricks. Reed and Wakabayashi gave a characterization of nonsolid bricks \cite{CLM2004}. In 2005, Carvalho, Lucchesi and Murty proved that a simple solid brick with $n$ vertices and $m$ edges has exactly $m - n + 1$ perfect matchings if and only if it is an odd wheel \cite{CLM2005}. They later proved that every simple planar solid brick is an odd wheel \cite{CLM2006}; consequently, every simple planar solid brick of order $n$ has exactly $2n - 2$ edges. It
is therefore natural to consider the maximum number of edges in a simple solid brick of a given order without assuming planarity. Murty proposed the following conjecture, which appears as Conjecture~12.3 in Lucchesi's lecture notes~\cite{Lucchesi2016}.

\begin{conjecture}\label{conj:murty}
There is a constant $k$ such that every simple solid brick of order $n$ has at most $kn$ edges.
\end{conjecture}

Several results are known regarding the maximum number of edges in bricks of a given order. Norine and Thomas proved that, for every even $n \ge 10$, the maximum number of edges in a minimal brick of order $n$ is $\frac{5n}{2} - 7$ \cite{NT2006}. Feng and Yan characterized the minimal bricks attaining this bound \cite{FY2025}. Zhou, Feng and Yan proved that every simple plane brick of order $n$ with exactly two faces of odd length has at most $2n - 3$ edges \cite{ZFY2025}. Furthermore, Zhang and Li established an upper bound of $\frac{n^2}{4}$ edges for simple solid bricks of order $n \ge 8$ \cite{ZL2026}.
 These results do not establish a linear upper bound for all simple solid bricks.
In this paper, we prove Conjecture~\ref{conj:murty} by showing that the maximum number of edges in a simple solid brick of order $n$ is $2n-2$.

\begin{figure}[!t]
\centering
\begin{tikzpicture}[
    x=1cm,y=1cm,
    edge/.style={draw=black,line width=.52pt,line cap=round,line join=round},
    diagonal/.style={edge,draw=figureaccent,line width=.83pt},
    cross/.style={preaction={draw=white,line width=2.65pt}},
    vertex/.style={circle,draw=black,fill=white,line width=.55pt,
                   minimum size=4.35pt,inner sep=0pt}]
  % A4: the seven rim edges and the seven spokes.
  \begin{scope}[xshift=-5.60cm]
    \foreach \i in {0,...,6}
      \coordinate (a\i) at ({90-360*\i/7}:1.59);
    \coordinate (h) at (0,0);
    \foreach \i in {0,...,6} \draw[edge] (h)--(a\i);
    \draw[edge] (a0)--(a1)--(a2)--(a3)--(a4)--(a5)--(a6)--cycle;
    \foreach \v in {h,a0,a1,a2,a3,a4,a5,a6} \node[vertex] at (\v) {};
  \end{scope}
  % B4: concentric squares of the cube; the two diagonals lie in the inner face.
  \begin{scope}
    \foreach \i in {0,...,3}{
      \coordinate (b\i) at ({45+90*\i}:2.08);
      \coordinate (c\i) at ({45+90*\i}:.97);}
    \draw[edge] (b0)--(b1)--(b2)--(b3)--cycle (c0)--(c1)--(c2)--(c3)--cycle;
    \foreach \i in {0,...,3} \draw[edge] (b\i)--(c\i);
    \draw[diagonal] (c0)--(c2);
    \draw[diagonal,cross] (c1)--(c3);
    \foreach \v in {b0,b1,b2,b3,c0,c1,c2,c3} \node[vertex] at (\v) {};
  \end{scope}
  % D4: the cyclic order is 0,1,...,7; opposite rungs are 04,15,26,37.
  % The two additional chords are 03 and 05. Only 23 and 56 cross.
  \begin{scope}[xshift=5.60cm]
    \coordinate (d0) at (0,1.59);
    \coordinate (d1) at (-1.57,.42);
    \coordinate (d2) at (-1.00,-1.38);
    \coordinate (d3) at (.71,-.01);
    \coordinate (d4) at (0,.47);
    \coordinate (d5) at (-.71,-.01);
    \coordinate (d6) at (1.00,-1.38);
    \coordinate (d7) at (1.57,.42);
    \draw[edge] (d0)--(d1)--(d2)--(d3)--(d4)--(d5);
    \draw[edge,cross] (d5)--(d6);
    \draw[edge] (d6)--(d7)--(d0);
    \foreach \i/\j in {0/4,1/5,2/6,3/7} \draw[edge] (d\i)--(d\j);
    \draw[diagonal] (d3)--(d0)--(d5);
    \foreach \i in {0,...,7} \node[vertex] at (d\i) {};
  \end{scope}
  \node[anchor=base,font=\small] at (-5.60,-1.99) {$W_4$};
  \node[anchor=base,font=\small] at (0,-1.99) {$B_4$};
  \node[anchor=base,font=\small] at (5.60,-1.99) {$D_4$};
\end{tikzpicture}
\caption{$W_4$: Odd wheel; $B_4$: $K_4$-capped cylinder; $D_4$: Chorded M\"obius ladder.}\label{fig:extremal-examples}
\end{figure}
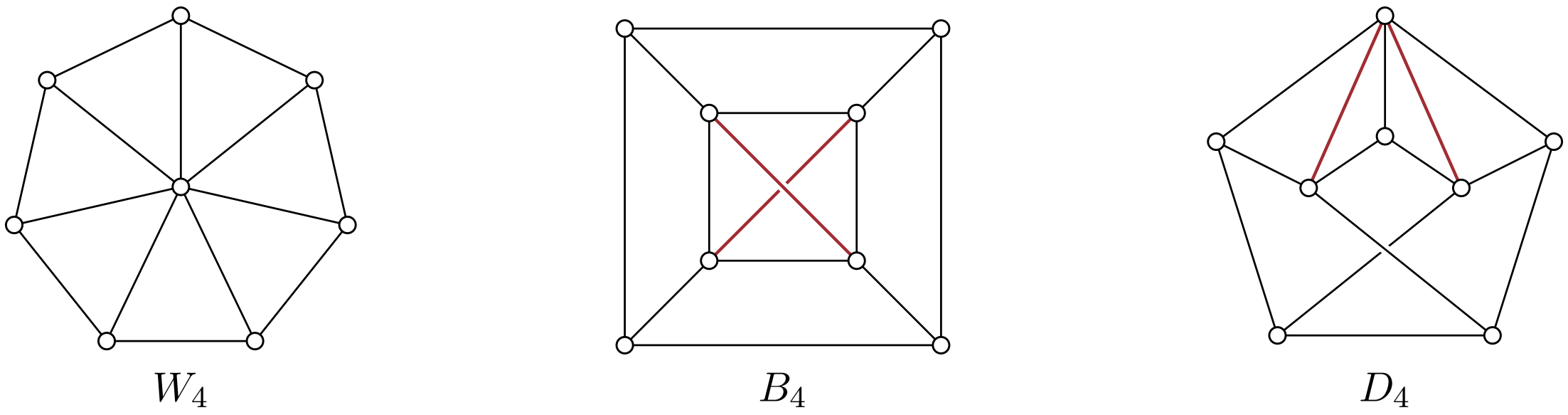

Let $k\ge 4$ be even, and let $W_k$ be an odd wheel with rim $C_{2k-1}$.
Besides odd wheels, there are nonplanar simple solid bricks that attain the bound. We give two such families.
For the first family, take a sequence of $\frac{k}{2}$ vertex-disjoint four-cycles. Label the vertices of each cycle $1,2,3,4$ in cyclic order. Join vertices with the same label on consecutive cycles, and add both diagonals of the first cycle. We call the resulting graph the \emph{$K_4$-capped cylinder} $B_k$.
For the second family, start with the cycle $v_0v_1\cdots v_{2k-1}v_0$. Join each pair of opposite vertices to form a M\"obius ladder, and then join $v_0$ to $v_3,v_5,\ldots,v_{2k-3}$. The resulting graph is the \emph{chorded M\"obius ladder} $D_k$.
Figure~\ref{fig:extremal-examples} shows the three graphs for $k=4$.
We now state our main result.

\begin{samepage}
\begin{theorem}\label{thm:main}
Let $G$ be a simple solid brick of order $n$. Then $|E(G)| \le 2n - 2$. Moreover, for every even integer $k\ge 4$, the graphs $W_k$, $B_k$ and $D_k$ all attain equality.
\end{theorem}
\end{samepage}

Since the only simple planar solid bricks are the odd wheels and every odd wheel has a vertex of degree three, no simple planar solid brick is $4$-connected \cite{CLM2006}. Lucchesi and Murty asked the following question about solid bricks in general.

\begin{problem}[\cite{LM2024}]\label{prob:4conn}
Do there exist solid bricks which are $4$-connected?
\end{problem}

By Theorem~\ref{thm:main}, the average degree of a simple solid brick is less than four, so there is at least one vertex of degree less than four. Thus the following corollary answers Problem~\ref{prob:4conn} in the negative.

\begin{corollary}\label{cor:no4conn}
There is no $4$-connected solid brick.
\end{corollary}

Since every brick is $3$-connected, its minimum degree is at least three. By Theorem~\ref{thm:main}, every simple solid brick has average degree less than four and therefore has a cubic vertex. We now consider how many cubic vertices a simple solid brick must have. Norine and Thomas proved that every minimal brick has at least three cubic vertices \cite{NT2006}. Lin, Zhang and Lu raised this lower bound to four \cite{LZL2014}. He and Lu proved that every solid minimal brick of order $n$ has at least $\frac{2n}{5}$ cubic vertices \cite{HL2024}.
Feng proved that there is a constant $\alpha>0$ such that every minimal brick of order $n$ and average degree at least $\frac{23}{5}$ has at least $\alpha n$ cubic vertices~\cite{Feng2025}.
In Corollary~\ref{cor:cubic}, we deduce from Theorem~\ref{thm:main} that every simple solid brick has at least four cubic vertices. Moreover, this bound is sharp.

\begin{corollary}\label{cor:cubic}
Let $G$ be a simple solid brick of order $n$. Then $G$ has at least four cubic vertices. It has exactly four if and only if $|E(G)| = 2n - 2$ and $\Delta(G) \le 4$.
\end{corollary}

In Section~\ref{sec:match-brace}, we use matchings and disjoint paths to study the neighbourhoods of stable sets in simple solid bricks. In Section~\ref{sec:thin-barriers}, we consider a simple solid brick with a cubic vertex. If a thin edge has a cubic endvertex, we delete that edge and take the retract. Otherwise, we use a maximal barrier to find a set of vertices whose contraction yields a smaller brick. In Section~\ref{sec:upper-bound}, we compare the numbers of vertices and edges before and after each reduction to prove Theorem~\ref{thm:main} by induction. We then deduce Corollaries~\ref{cor:no4conn} and~\ref{cor:cubic} from the edge bound.

\section{Preliminary results}\label{sec:match-brace}

In this section, we present some results needed for the study of simple solid bricks in Sections~\ref{sec:thin-barriers} and~\ref{sec:upper-bound}. We begin with properties of perfect matchings and fractional perfect matchings. We then study vertex-disjoint paths in bipartite graphs and use them to obtain a lower bound on the number of neighbours of a nonempty stable set in a simple solid brick.

\subsection{Matchings and fractional perfect matchings}\label{subsec:fpm}

For a graph $G$, let $\mathbb{R}^{E(G)}$ denote the space of real vectors with one coordinate for each edge of $G$. For $f \in \mathbb{R}^{E(G)}$ and $e \in E(G)$, the coordinate of $f$ corresponding to $e$ is denoted by $f(e)$. With each subset $F \subseteq E(G)$ we associate a vector $\chi^F \in \mathbb{R}^{E(G)}$, called the \emph{incidence vector} of $F$, where $\chi^F(e) = 1$ if $e \in F$ and $\chi^F(e) = 0$ if $e \notin F$. A \emph{fractional perfect matching} of $G$ is a vector $f \in \mathbb{R}^{E(G)}$ such that $f(e) \ge 0$ for every $e \in E(G)$ and, for every vertex $v \in V(G)$, the sum of $f(e)$ over the edges $e$ incident with $v$ is one. For every perfect matching $M$ of $G$, the incidence vector $\chi^M$ is a fractional perfect matching of $G$. We begin with characterizations of bricks and solid bricks.

\begin{theorem}[\cite{ELP1982}]\label{thm:brick-char}
A graph is a brick if and only if it is $3$-connected and bicritical.
\end{theorem}

\begin{theorem}[\cite{CLM2002I,LCKM2018}]\label{thm:solid-bricks}
A matching covered graph is solid if and only if each of its bricks is solid.
\end{theorem}

\begin{theorem}[\cite{CLM2004}]\label{thm:solid-char}
Let $G$ be a brick. Then the following statements are equivalent.
\begin{enumerate}[(i)]
\item $G$ is solid.
\item For any two vertex-disjoint odd cycles $C_1, C_2$ of $G$, the graph $G - (V(C_1) \cup V(C_2))$ has no perfect matching.
\item Every fractional perfect matching of $G$ is a convex combination of the incidence vectors of its perfect matchings.
\end{enumerate}
\end{theorem}

The following corollary is a consequence of Theorem~\ref{thm:solid-char}.

\begin{corollary}\label{cor:odd-cycle-nofpm}
If $C$ is an odd cycle of a solid brick $G$, then $G - V(C)$ has no fractional perfect matching.
\end{corollary}

\begin{proof}
Let $H = G - V(C)$, and suppose that $H$ has a fractional perfect matching $f$. For each $e \in E(G)$, define
\[
f'(e) =
\begin{cases}
f(e), & \text{if } e \in E(H),\\
\frac{1}{2}, & \text{if } e \in E(C),\\
0, & \text{if } e \in E(G) \setminus (E(H) \cup E(C)).
\end{cases}
\]
Let $v$ be a vertex of $G$. If $v \in V(H)$, we have $f'(e) = f(e)$ for $e \in E(H)$ and $f'(e) = 0$ for $e \in \partial_G(V(H))$. Since $f$ is a fractional perfect matching of $H$, the sum of $f'(e)$ over the edges $e$ of $G$ incident with $v$ is one. If $v \in V(C)$, exactly two edges of $C$ are incident with $v$, and $f'$ takes the value $\frac{1}{2}$ on each of them and zero on every other edge incident with $v$. Thus the sum is also one. Therefore $f'$ is a fractional perfect matching of $G$. By Theorem~\ref{thm:solid-char}(iii), write $f' = \sum_{j=1}^k \lambda_j \chi^{M_j}$, where $M_1, \dots, M_k$ are perfect matchings of $G$, $\lambda_j \ge 0$ for $1 \le j \le k$, and $\sum_{j=1}^k \lambda_j = 1$. Select an index $i$ with $\lambda_i > 0$. Since $C$ has odd order, $M_i$ contains an edge $e \in \partial_G(V(C))$. Hence $f'(e) \ge \lambda_i > 0$, contrary to $f'(e) = 0$.
\end{proof}

We shall use the following result of Tutte.

\begin{lemma}[\cite{Tutte1953}]\label{lem:tutte-fpm}
A graph $G$ has a fractional perfect matching if and only if $|N_G(I)| \ge |I|$ for every stable set $I$ of $G$.
\end{lemma}

The following lemma is a consequence of Lemma~\ref{lem:tutte-fpm}.

\begin{lemma}\label{lem:nofpm-stable}
Let $a, b$ be nonadjacent vertices of positive degree in a graph $G$. Suppose $H = G - \{a, b\}$ is connected, nontrivial and factor-critical, and set $U = N_G(a) \cup N_G(b)$. If $G$ has no fractional perfect matching and $|U| \ge 2$, then $H$ has a nonempty stable set $I$ such that $U \subseteq N_H(I)$ and $|N_H(I)| = |I| + 1$.
\end{lemma}

\begin{proof}
Since $a, b$ are nonadjacent and have positive degree, $b$ has a neighbour $y$ in $H$. As $H$ is factor-critical, $H - y$ has a perfect matching $M$. Then $M + by$ is a perfect matching of $G - a$. Similarly, $G - b$ has a perfect matching. Since $G$ has no fractional perfect matching, Lemma~\ref{lem:tutte-fpm} implies that $G$ has a stable set $I'$ with $|N_G(I')| < |I'|$. If $a \notin I'$, then $I' \subseteq V(G - a)$. Since $I'$ is stable, a perfect matching of $G - a$ matches every vertex of $I'$ to a distinct vertex of $N_G(I')$, giving $|N_G(I')| \ge |I'|$, a contradiction. Hence $a \in I'$. Similarly, $b \in I'$.

Let $I = I' \setminus \{a, b\}$. Since $I'$ is stable, $I$ is a stable set of $H$, and no vertex of $I$ is adjacent to $a$ or $b$ in $G$. Thus $N_G(I') = N_H(I) \cup U$. Since $|I'| = |I| + 2$, we obtain
\begin{equation}\label{eq:nhi-u}
|N_H(I) \cup U| = |N_G(I')| \le |I'| - 1 = |I| + 1.
\end{equation}
If $I = \emptyset$, this inequality gives $|U| \le 1$, contrary to $|U| \ge 2$. Hence $I \ne \emptyset$. Let $x$ be a vertex of $I$. Since $H$ is connected and nontrivial, $x$ has a neighbour $z$ in $H$. Since $I$ is stable, $z \notin I$. As $H$ is factor-critical, $H - z$ has a perfect matching, which matches every vertex of $I$ to a distinct vertex of $N_H(I) \setminus \{z\}$. Thus $|N_H(I)| - 1 \ge |I|$. By~\eqref{eq:nhi-u}, we have
\[
|I| + 1 \le |N_H(I)| \le |N_H(I) \cup U| \le |I| + 1.
\]
Consequently $|N_H(I)| = |N_H(I) \cup U| = |I| + 1$, which implies that $U \subseteq N_H(I)$.
\end{proof}

\begin{lemma}\label{lem:even-path}
Let $G$ be a graph and let $a, b \in V(G)$. If $G - a$ and $G - b$ have perfect matchings, then $G$ has an even $ab$-path $P$ such that $G - V(P)$ has a perfect matching.
\end{lemma}

\begin{proof}
If $a = b$, take $P$ to be the trivial path at $a$. Otherwise, let $M_a, M_b$ be perfect matchings of $G - a$ and $G - b$, respectively. Since $a$ is covered by $M_b$ but not by $M_a$, exactly one edge of $M_a \triangle M_b$ is incident with $a$; similarly, exactly one edge of $M_a \triangle M_b$ is incident with $b$. For every $x \in V(G) \setminus \{a, b\}$, let $e$ be the unique edge of $M_a$ incident with $x$, and let $f$ be the unique edge of $M_b$ incident with $x$. If $e = f$, then $e \notin M_a \triangle M_b$. If $e \ne f$, then $e, f \in M_a \triangle M_b$. Hence $a$ and $b$ are the only vertices of degree one in the subgraph of $G$ induced by $M_a \triangle M_b$. Consequently, the subgraph of $G$ induced by $M_a \triangle M_b$ contains an $ab$-path $P$, whose edges alternate between $M_b$ and $M_a$. Since the edge of $P$ incident with $a$ belongs to $M_b$ and the edge of $P$ incident with $b$ belongs to $M_a$, $P$ has even length. The matching $M_a \cap E(P)$ covers every vertex of $P$ except $a$. Hence $M_a \setminus E(P)$ is a perfect matching of $G - V(P)$.
\end{proof}

We next consider matchings that cover every vertex of one part of a bipartite graph.

\begin{theorem}[\cite{Hall1935}]\label{thm:hall}
A bipartite graph $G$ with bipartition $(A, B)$ has a matching that covers every vertex of $A$ if and only if $|N_G(X)| \ge |X|$ for every $X \subseteq A$.
\end{theorem}

\begin{lemma}\label{lem:bip-tight-set}
Let $G$ be a bipartite graph with bipartition $(A, B)$. Suppose that $G$ has a matching that covers every vertex of $B$. Then there is a set $X \subseteq B$ with $|N_G(X)| = |X|$ such that, for each $r \in A$, $r \in N_G(X)$ if and only if no matching of $G - r$ covers every vertex of $B$.
\end{lemma}

\begin{proof}
Since $G$ has a matching that covers every vertex of $B$, we have $|N_G(Y)| \ge |Y|$ for every $Y \subseteq B$. Let $X$ be the union of all sets $Y \subseteq B$ for which $|N_G(Y)| = |Y|$, and let $r \in A$. By Theorem~\ref{thm:hall}, no matching of $G-r$ covers every vertex of $B$ if and only if $|N_{G-r}(Y)| < |Y|$ for some $Y \subseteq B$.
For each $Y \subseteq B$, we have $N_{G-r}(Y) = N_G(Y) \setminus \{r\}$. Hence $|N_{G-r}(Y)| < |Y|$ if and only if $|N_G(Y)| = |Y|$ and $r \in N_G(Y)$. Thus no matching of $G-r$ covers every vertex of $B$ if and only if $r$ has a neighbour in one of the sets whose union is $X$, that is, if and only if $r \in N_G(X)$.

It remains to show that $|N_G(X)| = |X|$. Let $Y_1,Y_2 \subseteq B$ satisfy $|N_G(Y_i)| = |Y_i|$ for $i=1,2$. Since $N_G(Y_1 \cup Y_2) = N_G(Y_1) \cup N_G(Y_2)$ and $N_G(Y_1 \cap Y_2) \subseteq N_G(Y_1) \cap N_G(Y_2)$, we have
\begin{align*}
|Y_1 \cup Y_2| + |Y_1 \cap Y_2| &\le |N_G(Y_1 \cup Y_2)| + |N_G(Y_1 \cap Y_2)| \\
&\le |N_G(Y_1) \cup N_G(Y_2)| + |N_G(Y_1) \cap N_G(Y_2)| \\
&= |N_G(Y_1)| + |N_G(Y_2)| = |Y_1| + |Y_2|.
\end{align*}
Since $|Y_1 \cup Y_2| + |Y_1 \cap Y_2| = |Y_1| + |Y_2|$, equality holds throughout. In particular, $|N_G(Y_1 \cup Y_2)| = |Y_1 \cup Y_2|$. Since $X$ is the union of the finitely many sets $Y \subseteq B$ for which $|N_G(Y)| = |Y|$, induction on the number of sets in the union gives $|N_G(X)| = |X|$.
\end{proof}

\begin{lemma}\label{lem:bip-classes}
Let $G$ be a bipartite graph with bipartition $(A, B)$, where $|A| = |B| + 2$. There are pairwise disjoint subsets $A_1,\ldots,A_k$ of $A$ such that, for any distinct $r,s \in A$, the graph $G-r-s$ has a perfect matching if and only if $r \in A_i$ and $s \in A_j$ for some $i \ne j$.
\end{lemma}

\begin{proof}
For each $r \in A$, consider the set of vertices $t \in A \setminus \{r\}$ such that $G-r-t$ has a perfect matching. Omit $r$ if this set is empty. Place two of the remaining vertices in the same class if and only if they have the same set of possible vertices $t$. Denote the classes by $A_1,\ldots,A_k$, taking $k=0$ if no vertex remains. Suppose that $r,s\in A$ are distinct and that $G-r-s$ has a perfect matching. Then $t=s$ is a possible choice for $r$. For $s$, however, $t$ must be distinct from $s$. Hence $r$ and $s$ belong to different classes.

Now let $r$ and $s$ be distinct vertices of $A_1 \cup \cdots \cup A_k$, and suppose that $G-r-s$ has no perfect matching. We show that $r$ and $s$ belong to the same class. Let $t \in A \setminus \{r\}$ be any vertex for which $G-r-t$ has a perfect matching $M$. Since $G-r-s$ has no perfect matching, $t \ne s$. Since $s$ belongs to a class, there is a vertex $w \in A \setminus \{s\}$ such that $G-s-w$ has a perfect matching $M'$. In $G$, the only vertices not covered by $M$ are $r$ and $t$, and the only vertices not covered by $M'$ are $s$ and $w$. Since $M$ covers $s$ and $M'$ does not, $s$ has degree one in the subgraph of $G$ induced by $M \triangle M'$. The component containing $s$ is therefore a path $P$ whose edges belong alternately to $M \setminus M'$ and $M' \setminus M$. Since $M$ and $M'$ both cover every vertex of $B$, each vertex of $B$ is incident with either zero or two edges of $M \triangle M'$. Thus the other endvertex of $P$ lies in $A$. Since both endvertices lie in the same part of the bipartition, $P$ has even length. The edge of $P$ at $s$ belongs to $M$, so the edge at the other endvertex belongs to $M'$. The other endvertex of $P$ is therefore uncovered by $M$ and must be $r$ or $t$.

Set $M^*=(M \setminus E(P)) \cup (M' \cap E(P))$. On $P$, $M^*$ leaves $s$ uncovered and covers the other endvertex of $P$. Each internal vertex of $P$ is covered by exactly one edge of $M' \cap E(P)$, and $M^*$ agrees with $M$ outside $P$. If $P$ ended at $t$, then $M^*$ would leave only $r$ and $s$ uncovered, giving a perfect matching of $G-r-s$, a contradiction. Thus $P$ ends at $r$, and $M^*$ is a perfect matching of $G-s-t$. Interchanging $r$ and $s$, we conclude that for every $t \in A \setminus \{r,s\}$, the graph $G-r-t$ has a perfect matching if and only if $G-s-t$ has one. Since $G-r-s$ has no perfect matching, every possible choice of $t$ for $r$ or for $s$ lies in $A \setminus \{r,s\}$. By the definition of the classes $A_1,\ldots,A_k$, $r$ and $s$ belong to the same class.
\end{proof}

\subsection{Disjoint paths in bipartite graphs}\label{subsec:paths}

We begin with some definitions. A subgraph $H$ of $G$ is \emph{conformal} if both $H$ and $G - V(H)$ have perfect matchings. A simple graph $G_1$ is a \emph{matching minor} of $G$ if $G_1$ can be obtained from a conformal subgraph of $G$ by bicontractions. When forming a matching minor, we delete all but one edge between each pair of adjacent vertices after each bicontraction.
Let $C$ be a cycle in a graph $G$. Two vertex-disjoint paths $P_1, P_2$ form a \emph{cross} over $C$ if neither has an internal vertex on $C$ and their endvertices are $a, c$ and $b, d$, respectively, where $a, b, c, d$ are distinct and occur in this order on $C$. Now suppose that $G$ has a perfect matching and that $C$ is conformal. A cross $P_1, P_2$ over $C$ is a \emph{conformal cross} if $H = C \cup P_1 \cup P_2$ has a perfect matching and $H$ is a conformal subgraph of $G$.
We next consider conformal crosses in braces.

\begin{theorem}[\cite{GW2026}]\label{thm:conf-cross}
For a brace $G$ and a four-cycle $C$ of $G$, there is a conformal cross over $C$ in $G$ if and only if $K_{3,3}$ is a matching minor of $G$.
\end{theorem}

To \emph{bisubdivide} an edge $uv$ is to replace it by a $uv$-path with an even number of new internal vertices. A \emph{bisubdivision} of a graph $G$ is a graph obtained from $G$ by bisubdividing each edge in a subset of $E(G)$.

\begin{theorem}[\cite{RST1999}]\label{thm:rst}
Let $G$ be a simple brace of order $n \ge 3$ with more than $2n - 4$ edges. Then $G$ has a bisubdivision $H$ of $K_{3,3}$ such that $G - V(H)$ has a perfect matching.
\end{theorem}

We use Theorems~\ref{thm:conf-cross} and~\ref{thm:rst} to prove the following result on vertex-disjoint paths.

\begin{theorem}\label{thm:dense-brace-cross}
Let $G$ be a simple brace with more than $2|V(G)| - 4$ edges, and let $C=abcda$ be a four-cycle of $G$. Then $G$ has vertex-disjoint paths $P_1$ from $a$ to $c$ and $P_2$ from $b$ to $d$ such that $G - V(P_1) - V(P_2)$ has a perfect matching.
\end{theorem}

\begin{proof}
By Theorem~\ref{thm:rst}, $G$ contains a bisubdivision $H$ of $K_{3,3}$ such that $G - V(H)$ has a perfect matching.
Let $M_0$ be a perfect matching of $K_{3,3}$. For each edge $uv$ of $K_{3,3}$, let $P_{uv}$ be the path of odd length that replaces $uv$ in $H$. If $uv \in M_0$, match the vertices of $P_{uv}$ in consecutive pairs from $u$ to $v$; if $uv \notin M_0$, match only its internal vertices in consecutive pairs. Thus every internal vertex of $P_{uv}$ is covered, and $u$ and $v$ are covered on $P_{uv}$ if and only if $uv \in M_0$. Since each vertex of $K_{3,3}$ is incident with exactly one edge of $M_0$, the union of the matchings on the paths $P_{uv}$ is a perfect matching of $H$. For each $uv$, some perfect matchings of $K_{3,3}$ contain $uv$ and others do not, so every edge of $P_{uv}$ occurs in a perfect matching of $H$. Since $G - V(H)$ also has a perfect matching, $H$ is conformal in $G$. Bicontracting vertices of degree two in $H$ until each $P_{uv}$ is a single edge yields $K_{3,3}$. Hence $K_{3,3}$ is a matching minor of $G$.
By Theorem~\ref{thm:conf-cross}, $G$ has an $ac$-path $P_1$ and a $bd$-path $P_2$ that form a conformal cross over $C$. Thus $P_1$ and $P_2$ are vertex-disjoint and $G - V(C \cup P_1 \cup P_2)$ has a perfect matching. The four vertices of $C$ are the endvertices of $P_1$ and $P_2$, so this is a perfect matching of $G - V(P_1) - V(P_2)$.
\end{proof}

We use the following characterization of braces in the proof of Lemma~\ref{lem:bip-two-paths}.

\begin{theorem}[\cite{Plummer1986,LM2024}]\label{thm:brace-char}
A simple bipartite graph $G$ with bipartition $(A, B)$, where $|A| = |B|$ and $|A| \ge 3$, is a brace if and only if $|N_G(X)| \ge |X| + 2$ for all $X \subseteq A$ such that $0 < |X| < |A| - 1$.
\end{theorem}

In the proof of Lemma~\ref{lem:stable-surplus}, we use the following lemma to complete two paths of odd length to vertex-disjoint odd cycles.

\begin{lemma}\label{lem:bip-two-paths}
Let $G$ be a simple bipartite graph with bipartition $(A, B)$, where $|A| \ge 2$ and $|B| = |A| + 2$. Suppose that $|N_G(S)| \ge |S| + 3$ for every nonempty proper subset $S$ of $A$. Then, for any four distinct vertices $a, b, c, d \in B$, there are vertex-disjoint paths $P_1$ joining $a$ to $b$ and $P_2$ joining $c$ to $d$ such that $G - V(P_1) - V(P_2)$ has a perfect matching.
\end{lemma}

\begin{proof}
We use induction on $|A|$. Suppose that $|A| = q$. Let $G'$ be obtained from $G$ by adding two new vertices $p_1, p_2$, joining $p_1$ to $a, b, c$ and $p_2$ to $a, b, d$. Then $G'$ is a bipartite graph with bipartition $(A \cup \{p_1, p_2\}, B)$. Since $q \ge 2$, applying the hypothesis with $S = \{x\}$ gives $d_G(x) \ge 4$ for every $x \in A$. Since $G$ is bipartite, $|E(G)| \ge 4q$. Since $G'$ is obtained from $G$ by adding two vertices and the six edges $p_1a, p_1b, p_1c, p_2a, p_2b, p_2d$, it has $2q + 4$ vertices and $|E(G)| + 6$ edges. Hence
\[
|E(G')| \ge 4q + 6 > 4q + 4 = 2|V(G')| - 4.
\]
Suppose that $G'$ is a brace. The graph $G'$ contains the four-cycle $p_1ap_2bp_1$. By Theorem~\ref{thm:dense-brace-cross}, there are vertex-disjoint paths $Q$ joining $p_1$ to $p_2$ and $P_1$ joining $a$ to $b$ such that $G' - V(Q) - V(P_1)$ has a perfect matching $M$. Since $P_1$ and $Q$ are vertex-disjoint and $a, b \in V(P_1)$, the edges of $Q$ incident with $p_1, p_2$ are $p_1c, dp_2$, respectively. Set $P_2 = Q - p_1 - p_2$. Then the $ab$-path $P_1$ and the $cd$-path $P_2$ are vertex-disjoint in $G$. Since $G' - V(Q) - V(P_1) = G - V(P_1) - V(P_2)$, $M$ is a perfect matching of $G - V(P_1) - V(P_2)$.

Suppose that $G'$ is not a brace. Since each part of $G'$ has $q + 2$ vertices, by Theorem~\ref{thm:brace-char}, there is a nonempty set $Z \subseteq A \cup \{p_1, p_2\}$ such that $|Z| \le q$ and $|N_{G'}(Z)| \le |Z| + 1$. Let $S = Z \cap A$. If $S = \emptyset$, then $Z$ is $\{p_1\}$, $\{p_2\}$ or $\{p_1, p_2\}$, so $|N_{G'}(Z)| = |Z| + 2$, contrary to $|N_{G'}(Z)| \le |Z| + 1$. If $S = A$, then $A \subseteq Z$ and $|Z| \le |A|$, so $Z = A$. Let $x$ be a vertex of $A$. Since $A \setminus \{x\}$ is a nonempty proper subset of $A$, we have $|N_G(A \setminus \{x\})| \ge |A \setminus \{x\}| + 3 = q + 2$, and hence $|N_{G'}(Z)| \ge q + 2 > |Z| + 1$, again a contradiction. Thus $S$ is a nonempty proper subset of $A$, and
\[
|S| + 3 \le |N_G(S)| \le |N_{G'}(Z)| \le |Z| + 1 \le |S| + 3.
\]
Hence equality holds throughout. Since $|Z| = |S| + 2$ and $Z \setminus S \subseteq \{p_1, p_2\}$, we have $Z = S \cup \{p_1, p_2\}$. Since $N_G(S) \subseteq N_{G'}(Z)$ and $|N_G(S)| = |N_{G'}(Z)|$, we have $N_G(S) = N_{G'}(Z)$. Let $W = N_G(S)$, where $|W| = |S| + 3$. Since $p_1, p_2 \in Z$, we have $a, b, c, d \in N_{G'}(Z) = W$. Since $|Z| = |S| + 2 \le q$, we have $|S| \le q - 2$. Since $1 \le |S| \le q - 2$, we have $q \ge 3$. Thus the lemma holds for $q = 2$.

Let $O = A \setminus S$ and $D = B \setminus W$. Then $|D| = |O| - 1$. Since $N_G(S) = W$, no edge joins $S$ to $D$. We next show that $G[O \cup D] - w$ has a perfect matching for every $w \in O$. Every edge between $O \cup D$ and $S \cup W$ has one endvertex in $O$ and the other in $W$. Let $w$ be any vertex of $O$. For every nonempty $U \subseteq O \setminus \{w\}$, since $S \cup U$ is a nonempty proper subset of $A$, we have $|N_G(S \cup U)| \ge |S| + |U| + 3$. Since $N_G(S) = W$ and $|W| = |S| + 3$, we have $|N_G(U) \cap D| = |N_G(S \cup U)| - |W| \ge |U|$. The graph $G[O \cup D] - w$ has bipartition $(O \setminus \{w\}, D)$. Since $|O \setminus \{w\}| = |D|$, by Theorem~\ref{thm:hall}, $G[O \cup D] - w$ has a perfect matching $M_w$.

Let $G''$ be the underlying simple graph of $G/(O \cup D)$, and denote the contraction vertex by $z$. Then $G''$ has bipartition $(S \cup \{z\}, W)$. For every nonempty $X \subseteq S$, all neighbours of $X$ in $G$ belong to $W$, so $N_{G''}(X) = N_G(X)$. Since $X \subseteq S \subsetneq A$, we have $|N_{G''}(X)| = |N_G(X)| \ge |X| + 3$. For $X \subsetneq S$, we have $N_{G''}(X \cup \{z\}) = N_G(O \cup X) \cap W$. Since $O \cup X$ is a nonempty proper subset of $A$, we have $|N_G(O \cup X)| \ge |O| + |X| + 3$. Since $B \setminus W = D$, at most $|D|$ neighbours of $O \cup X$ lie outside $W$. Hence $X \cup \{z\}$ has at least $|O| + |X| + 3 - |D| = |X| + 4$ neighbours in $G''$. Thus $G''$ satisfies the hypotheses of the lemma. Since $2 \le |S \cup \{z\}| = |S| + 1 < q$, by the induction hypothesis, there are an $ab$-path $P_1$ and a $cd$-path $P_2$ in $G''$ such that $P_1$ and $P_2$ are vertex-disjoint and $G'' - V(P_1) - V(P_2)$ has a perfect matching $M$.

If $z \notin V(P_1) \cup V(P_2)$, let $zy$ be the unique edge of $M$ incident with $z$. Since $zy \in E(G'')$, there is an edge $oy$ of $G$ with $o \in O \cup D$. Since $y \in W$ and no edge joins $D$ to $W$, we have $o \in O$. Since $o \in O$, $G[O \cup D] - o$ has a perfect matching $M_o$. Since $z \notin V(P_1) \cup V(P_2)$, the paths $P_1, P_2$ are also paths in $G$. The matching $M \setminus \{zy\}$ covers every vertex of $G'' - V(P_1) - V(P_2)$ except $z, y$, and $M_o$ covers every vertex of $O \cup D$ except $o$. Hence $(M \setminus \{zy\}) \cup \{oy\} \cup M_o$ is a perfect matching of $G - V(P_1) - V(P_2)$. Suppose now that $z \in V(P_i)$, where $i \in \{1, 2\}$. Since $a, b, c, d \in W$ and $z \notin W$, $z$ is an internal vertex of $P_i$. Let $y, y' \in W$ be the two neighbours of $z$ on $P_i$. Since $yz, zy' \in E(G'')$ and no edge joins $D$ to $W$, there are vertices $u, v \in O$ such that $yu, vy' \in E(G)$. Since $G[O \cup D] - u$ and $G[O \cup D] - v$ have perfect matchings $M_u$ and $M_v$, respectively, Lemma~\ref{lem:even-path} implies that $G[O \cup D]$ has an even $uv$-path $P$ such that $G[O \cup D] - V(P)$ has a perfect matching $M'$. If $u = v$, take $P$ to be the trivial path at $u$ and set $M' = M_u$. If $z \in V(P_1)$, let $Q_1$ be obtained from $P_1$ by replacing the subpath $yzy'$ by the path $yu \cup P \cup vy'$, and set $Q_2 = P_2$. If $z \in V(P_2)$, let $Q_2$ be obtained from $P_2$ by replacing the subpath $yzy'$ by the path $yu \cup P \cup vy'$, and set $Q_1 = P_1$. The paths $P_1, P_2$ are vertex-disjoint, and every vertex of $P_1 \cup P_2$ other than $z$ lies in $S \cup W$. Since $V(P) \subseteq O \cup D$ and $(O \cup D) \cap (S \cup W) = \emptyset$, the $ab$-path $Q_1$ and the $cd$-path $Q_2$ are vertex-disjoint in $G$. Since $z \in V(P_1) \cup V(P_2)$, $M$ contains no edge incident with $z$ and is also a matching of $G[S \cup W]$. The replacement does not change the vertices of $S \cup W$ on the paths, so $M$ covers precisely the vertices of $S \cup W$ outside $Q_1 \cup Q_2$. The matching $M'$ covers every vertex of $(O \cup D) \setminus V(P)$ and no other vertex. Since $S \cup W$ and $O \cup D$ partition $V(G)$, $M \cup M'$ is a perfect matching of $G - V(Q_1) - V(Q_2)$.
\end{proof}

\subsection{Stable sets and common neighbours}\label{subsec:stable}

In this subsection, we study the number of neighbours of a stable set and the common neighbours of two vertices in a solid brick.

\begin{lemma}\label{lem:stable-surplus}
Let $G$ be a simple solid brick, and let $I$ be a nonempty stable set of $G$. Then $|N_G(I)| \ge |I| + 2$; moreover, if every vertex of $I$ has degree at least four in $G$, then $|N_G(I)| \ge |I| + 3$.
\end{lemma}

\begin{proof}
By Theorem~\ref{thm:brick-char}, $G$ is $3$-connected and bicritical. Since $G$ is simple and $3$-connected, every vertex has at least three distinct neighbours. For any nonempty stable set $I'$ of $G$, let $u, v$ be distinct vertices of $N_G(I')$, and let $M'$ be a perfect matching of $G - u - v$. Since $I'$ is a stable set, $M'$ matches each vertex of $I'$ with a distinct vertex of $N_G(I') \setminus \{u, v\}$. Hence $|I'| \le |N_G(I') \setminus \{u, v\}| = |N_G(I')| - 2$.

Suppose now that every vertex of $I$ has degree at least four in $G$, and assume for a contradiction that $|N_G(I)| = |I| + 2$. Let $I_0$ be a nonempty subset of $I$ of minimum cardinality such that $|N_G(I_0)| = |I_0| + 2$. Since $G$ is simple and every vertex of $I_0$ has degree at least four, $|I_0| \ge 2$. Let $W = N_G(I_0)$ and $U = V(G) \setminus (I_0 \cup W)$. Let $a, b$ be distinct vertices of $W$, choose a perfect matching $M_{a,b}$ of $G - a - b$, and set $M_0 = M_{a,b} \cap E(G[U])$. Since $I_0$ is stable and $|W \setminus \{a, b\}| = |I_0|$, the matching $M_{a,b}$ matches $I_0$ onto $W \setminus \{a, b\}$; as no vertex of $U$ has a neighbour in $I_0$, $M_0$ is a perfect matching of $G[U]$. Next, let $x, y$ be distinct vertices of $I_0$, choose a perfect matching $M_{x,y}$ of $G - x - y$, and set $M_1 = M_{x,y} \cap E(G[W \cup U])$. The only edges of $M_{x,y}$ not in $M_1$ are the $|I_0| - 2$ edges joining $I_0 \setminus \{x, y\}$ to $W$, so $M_1$ covers every vertex of $U$ and exactly four vertices of $W$.

In the graph with vertex set $W \cup U$ and edge set $M_0 \triangle M_1$, the four vertices of $W$ covered by $M_1$ have degree one and the remaining vertices of $W$ are isolated. Since both matchings cover every vertex of $U$, each vertex of $U$ has degree zero or two in this graph. Thus there are two nontrivial path components $P_1$ and $P_2$, both with endvertices in $W$ and internal vertices in $U$. For $i=1,2$, denote the endvertices of $P_i$ by $u_i$ and $v_i$. Since the first and last edges of each $P_i$ belong to $M_1$, each $P_i$ has odd length.

Let $H$ be the bipartite subgraph of $G$ with bipartition $(I_0, W)$ consisting of all edges joining $I_0$ to $W$. For every nonempty proper subset $X$ of $I_0$, we have $|N_G(X)| \ge |X| + 2$, and strict inequality holds by the minimality of $|I_0|$; hence $|N_H(X)| = |N_G(X)| \ge |X| + 3$. By Lemma~\ref{lem:bip-two-paths}, $H$ has a $u_1v_1$-path $Q_1$ and a $u_2v_2$-path $Q_2$ such that $Q_1$ and $Q_2$ are vertex-disjoint and $H - V(Q_1) - V(Q_2)$ has a perfect matching $M_2$. Since the only vertices of $P_i$ in $H$ are its endvertices $u_i$ and $v_i$, which lie in the same part $W$ of $H$, each $Q_i$ has even length, and $C_1 = P_1 \cup Q_1$ and $C_2 = P_2 \cup Q_2$ are vertex-disjoint odd cycles of $G$.

Set $M_3 = M_0 \setminus (E(P_1) \cup E(P_2))$. Since the edges removed from $M_0$ cover precisely the internal vertices of $P_1$ and $P_2$, the matching $M_3$ covers precisely the vertices of $U$ outside $C_1 \cup C_2$, while $M_2$ covers precisely the vertices of $H$ outside $C_1 \cup C_2$. Since $U$ and $V(H)$ partition $V(G)$, $M_3 \cup M_2$ is a perfect matching of $G - V(C_1) - V(C_2)$, contradicting Theorem~\ref{thm:solid-char}(ii).
\end{proof}

We next prove two lemmas on common neighbours.

\begin{lemma}\label{lem:surplus-two-common}
Let $I$ be a nonempty stable set of a solid brick $G$. If $|N_G(I)| = |I| + 2$, then any two distinct vertices outside $I \cup N_G(I)$ have at most two common neighbours in $N_G(I)$.
\end{lemma}

\begin{proof}
Let $H$ be the bipartite subgraph consisting of all edges between $I$ and $N_G(I)$, and let $R = V(G) \setminus (I \cup N_G(I))$. By Theorem~\ref{thm:brick-char}, for every two-element set $X \subseteq N_G(I)$, the graph $G - X$ has a perfect matching $F_X$. Set $M_X = F_X \cap E(H)$. Since $I$ is stable and $|N_G(I) \setminus X| = |I|$, $F_X$ matches $I$ onto $N_G(I) \setminus X$. Thus $M_X$ is a perfect matching of $H-X$ for every two-element set $X\subseteq N_G(I)$. Fix one such $X$ and denote the perfect matching $F_X \cap E(G[R])$ of $G[R]$ by $M_R$.

Suppose that $b, b' \in R$ have three common neighbours in $N_G(I)$. Choose a perfect matching $M$ of $G - b - b'$. It matches $I$ onto $N_G(I) \setminus \{p, q\}$ for distinct $p, q \in N_G(I)$. Let $M_0 = M \cap E(G[N_G(I) \cup R])$. The matching $M_0$ covers every vertex of $\{p, q\} \cup (R \setminus \{b, b'\})$ and no other vertex, whereas $M_R$ covers every vertex of $R$ and no other vertex. Thus the subgraph of $G[N_G(I) \cup R]$ induced by $M_0 \triangle M_R$ has two path components with endvertices $b, b', p, q$. Denote the path component with endvertex $b$ by $P_1$, and the other path component by $P_2$. Every internal vertex of $P_1, P_2$ lies in $R$.

Suppose first that $P_1$ joins $b$ to $b'$, so $P_2$ joins $p$ to $q$. Since both end edges of $P_1$ belong to $M_R$ and both end edges of $P_2$ belong to $M_0$, $P_1, P_2$ have odd length. Select a common neighbour $s \in N_G(I) \setminus \{p, q\}$ of $b, b'$. Since $H - s - p$ and $H - s - q$ have perfect matchings $M_{\{s,p\}}$ and $M_{\{s,q\}}$, respectively, Lemma~\ref{lem:even-path} implies that $H - s$ has an even $pq$-path $Q$ such that $H - s - V(Q)$ has a perfect matching $M'$. The path $P_1$, together with $bs, b's$, forms an odd cycle $C_1$, and $P_2 \cup Q$ is an odd cycle $C_2$. Since $Q$ avoids $s$ and the internal vertices of $P_1, P_2$ lie in $R$, $C_1, C_2$ are vertex-disjoint.

Otherwise, after interchanging $p, q$ if necessary, $P_1$ joins $b$ to $p$ and $P_2$ joins $b'$ to $q$. Since each of $P_1, P_2$ has one end edge in $M_R$ and the other in $M_0$, $P_1, P_2$ have even length. Select distinct common neighbours $s, t \in N_G(I)$ of $b, b'$. The path components of the subgraph of $H$ induced by $M_{\{p,q\}} \triangle M_{\{s,t\}}$ have endvertices in $\{p, q\} \triangle \{s, t\}$. Each path has even length because its endvertices lie in $N_G(I)$, so one endvertex is uncovered by $M_{\{p,q\}}$ and the other by $M_{\{s,t\}}$. If $\{p, q\} \cap \{s, t\} = \emptyset$, take the two path components. If $|\{p, q\} \cap \{s, t\}| = 1$, take the unique path component and the trivial path at the common vertex. If $\{p, q\} = \{s, t\}$, take the trivial paths at $p$ and $q$. After interchanging $s, t$ if necessary, denote the resulting even $ps$-path by $Q_1$ and the even $qt$-path by $Q_2$. The paths $Q_1, Q_2$ are vertex-disjoint. Set $M' = M_{\{p,q\}} \setminus (E(Q_1) \cup E(Q_2))$. Since $M_{\{p,q\}} \cap (E(Q_1) \cup E(Q_2))$ covers every vertex of $Q_1 \cup Q_2$ except $p, q$, $M'$ is a perfect matching of $H - V(Q_1) - V(Q_2)$. Adding $bs$ to $P_1 \cup Q_1$ gives an odd cycle $C_1$, and adding $b't$ to $P_2 \cup Q_2$ gives an odd cycle $C_2$. The internal vertices of $P_1, P_2$ lie in $R$, so $C_1, C_2$ are vertex-disjoint.

In either case, set $M_R' = M_R \setminus (E(P_1) \cup E(P_2))$. The matching $M_R \cap (E(P_1) \cup E(P_2))$ covers every vertex of $R \cap (V(P_1) \cup V(P_2))$. Thus $M_R'$ covers precisely the vertices of $R$ outside $C_1 \cup C_2$, and $M'$ covers precisely the vertices of $I \cup N_G(I)$ outside $C_1 \cup C_2$. Consequently $M_R' \cup M'$ is a perfect matching of $G - V(C_1) - V(C_2)$. Since $G$ is solid, Theorem~\ref{thm:solid-char}(ii) implies that $G - V(C_1) - V(C_2)$ has no perfect matching, a contradiction.
\end{proof}

\begin{lemma}\label{lem:three-common}
Let $s, t$ be distinct vertices of a solid brick $G$, and let $A$ be a set of three common neighbours of $s, t$. If $p \notin A \cup \{s, t\}$ is adjacent to $s$ or $t$, then $G - (A \cup \{s, t, p\})$ has no perfect matching.
\end{lemma}

\begin{proof}
Suppose that $M$ is a perfect matching of $G - (A \cup \{s, t, p\})$. Interchanging $s, t$ if necessary, assume that $ps \in E(G)$. By Theorem~\ref{thm:brick-char}, choose a perfect matching $M'$ of $G - s - t$. The vertices of $A \cup \{p\}$ are covered by $M'$ but not by $M$, and every other vertex of $G - s - t$ is covered by $M$ and $M'$. Hence the subgraph induced by $M \triangle M'$ has two path components with endvertices $A \cup \{p\}$. Since each path starts and ends with an edge of $M'$, each has odd length. Write $A = \{a, b, c\}$ so that the two components are a $pa$-path $P_1$ and a $bc$-path $P_2$. The path $P_1$, together with $ps, sa$, forms an odd cycle $C_1$, and $P_2$, together with $bt, tc$, forms an odd cycle $C_2$. Since $s, t$ lie outside $P_1, P_2$, the cycles $C_1, C_2$ are vertex-disjoint. The matching $M \cap E(P_i)$ covers precisely the internal vertices of $P_i$, for $i = 1, 2$. Hence $M \setminus (E(P_1) \cup E(P_2))$ is a perfect matching of $G - V(C_1) - V(C_2)$. By Theorem~\ref{thm:solid-char}(ii), this contradicts the solidity of $G$.
\end{proof}

\section{Cubic vertices and thin edges in solid bricks}\label{sec:thin-barriers}

To prove that a simple solid brick $G$ of order $n \ge 6$ has at most $2n-2$ edges, we consider here the case in which $G$ has a cubic vertex. In Subsection~\ref{subsec:thin}, we consider a thin edge $e$ with a cubic endvertex. We show that the retract of $G-e$ is obtained by one or two bicontractions and has at most three more edges than its underlying simple graph. In Subsection~\ref{subsec:choosing}, we present several results on maximal barriers that we use in the second case. In Subsection~\ref{subsec:no-thin-cubic}, we assume that no thin edge has a cubic endvertex. We find a removable edge $e$ and a nontrivial maximal barrier $B$ of $G-e$ such that $(G-e)-B$ has exactly three isolated vertices.

\subsection{Bricks with a thin edge incident with a cubic vertex}\label{subsec:thin}

We begin with a theorem on removable edges.

\begin{theorem}[\cite{CLM2012}]\label{thm:solid-rem}
If $e$ is a removable edge of a solid matching covered graph $G$, then $e$ is $b$-invariant and $G - e$ is solid.
\end{theorem}

The next two lemmas concern bicontractions and underlying simple graphs.

\begin{lemma}[\cite{LCKM2018}]\label{lem:bicontract-solid}
Let $v$ be a vertex of degree two in a solid matching covered graph $G$ of order at least four. The graph obtained by bicontracting $v$ is solid and matching covered.
\end{lemma}

\begin{lemma}[\cite{LM2024}]\label{lem:simple-solid}
The underlying simple graph of a solid brick is a solid brick.
\end{lemma}

We consider a thin edge that lies in a triangle and has two cubic endvertices.

\begin{lemma}\label{lem:thin-triangle}
Let $e=uv$ be a thin edge in a triangle of a simple solid brick $G$ of order at least six, with both $u$ and $v$ cubic. Bicontracting $u$ and then $v$ in $G-e$ yields its retract $G_1$. If $G'$ is the underlying simple graph of $G_1$, then $|E(G_1)|-|E(G')|\le 2$.
\end{lemma}

\begin{proof}
Let $g$ be a common neighbour of $u, v$, and let $a, b$ be the remaining neighbours of $u, v$, respectively. If $a=b$, then $G-\{a,g\}$ has a component with vertex set $\{u,v\}$ and, since $G$ has at least six vertices, has other vertices as well. This contradicts the $3$-connectivity of $G$ by Theorem~\ref{thm:brick-char}. Thus $a \ne b$. Every perfect matching of $G - e$ matches $u, v$ to two vertices of $\{a, g, b\}$. Consequently no edge with both endvertices in $\{a, g, b\}$ belongs to a perfect matching of $G - e$. Since $G - e$ is matching covered, $\{a, g, b\}$ is stable.

Bicontracting $u$ identifies $a, u, g$ to a single vertex. Since $v$ still has degree two, with distinct neighbours $b$ and the contraction vertex, we next bicontract $v$. The two bicontractions identify the path $augvb$ to a vertex $w$. The four edges $au, ug, gv, vb$ are deleted, and each is counted once in $d_G(a) + d_G(b) + d_G(g)$. Hence $w$ has degree $d_G(a) + d_G(b) + d_G(g) - 4 \ge 5$. Since parallel edges are retained, every vertex outside $augvb$ has its original degree in $G$, which is at least three. Thus the resulting graph is $G_1$.

Let $\ell$ be the number of edges deleted from $G_1$ to obtain $G'$. Let $H = G - \{a, u, g, v, b\} = G_1 - w = G' - w$. For $x \in \{a, b, g\}$, let $A_x = N_G(x) \cap V(H)$. The vertex $a$ has $u$ as its only neighbour on $augvb$, and $b$ has $v$ as its only neighbour on $augvb$. Since $a, b$ have degree at least three, $|A_a|, |A_b| \ge 2$. All parallel edges of $G_1$ join $w$ to a vertex of $H$. For $z \in V(H)$, every edge joining $z$ to a vertex of $\{a, b, g\}$ becomes an edge joining $w$ to $z$. In passing from $G_1$ to $G'$, we discard one edge between $w$ and $z$ when $z \in A_a \cap A_b$, and one further edge when $z \in A_g \cap (A_a \cup A_b)$. Hence
\[
\ell = |A_a \cap A_b| + |A_g \cap (A_a \cup A_b)|.
\]
Since $e$ is thin, its deletion leaves a matching covered graph whose retract $G_1$ is a brick. By Theorem~\ref{thm:solid-rem} and Lemma~\ref{lem:bicontract-solid}, $G_1$ is solid, so $G'$ is a solid brick by Lemma~\ref{lem:simple-solid}.

First consider the case in which $A_a \cap A_b = \emptyset$. We show that $|A_a \cap A_g| \le 1$. Suppose, to the contrary, that $A_a \cap A_g$ contains two distinct vertices $q$ and $s$. Since $G'$ is bicritical by Theorem~\ref{thm:brick-char}, choose a perfect matching $F'$ of $G' - q - s$, and let $wx$ be the edge of $F'$ incident with $w$. Then $x \notin \{q, s\}$ and $x \in A_a \cup A_b \cup A_g$. Let $M = F' \setminus \{wx\}$, which is a perfect matching of $H - \{q, s, x\}$. The vertices $u, q, s$ are common neighbours of $a, g$. If $x \in A_a \cup A_g$, then $x$ is adjacent to $a$ or $g$, and $M \cup \{vb\}$ is a perfect matching of $G - \{a, g, u, q, s, x\}$, contrary to Lemma~\ref{lem:three-common} applied to $a, g$, their three common neighbours $u, q, s$, and the vertex $x$. Otherwise $x \in A_b$, and $M \cup \{bx\}$ is a perfect matching of $G - \{a, g, u, q, s, v\}$. Since $v$ is adjacent to $g$, by Lemma~\ref{lem:three-common} applied to $a, g$, their common neighbours $u, q, s$, and the vertex $v$, the graph $G - \{a, g, u, q, s, v\}$ has no perfect matching, a contradiction. Thus $|A_a \cap A_g| \le 1$. Interchanging $a, b$ and $u, v$ gives $|A_b \cap A_g| \le 1$. Since $A_a \cap A_b = \emptyset$, it follows that $\ell \le 1 + 1 = 2$.

Now suppose that $A_a\cap A_b\ne\emptyset$. Since $G'$ is $3$-connected and bicritical, $H=G'-w$ is connected and factor-critical. Also, $|A_a|\ge2$, so $H$ is nontrivial. By Corollary~\ref{cor:odd-cycle-nofpm}, deleting the triangle $ugvu$ from $G$ leaves a graph with no fractional perfect matching. In $G-\{u,g,v\}$, the vertices $a,b$ are nonadjacent, their neighbour sets $A_a,A_b$ each have at least two vertices, and deleting $a,b$ leaves $H$. By Lemma~\ref{lem:nofpm-stable}, $H$ has a nonempty stable set $I$ such that $Z=N_H(I)$ contains $A_a\cup A_b$ and $|Z|=|I|+1$. Neither $a$ nor $b$ has a neighbour in $I$, since $I$ is disjoint from $Z$. Neither $u$ nor $v$ has a neighbour in $H$. Thus $N_G(I)\subseteq Z\cup\{g\}$. Since $H$ is induced in $G$, $I$ is also stable in $G$. Lemma~\ref{lem:stable-surplus} implies that $|N_G(I)|\ge |I|+2$, so $P=N_G(I)=Z\cup\{g\}$. Since $a,b\notin I\cup P$ and $A_a\cap A_b\subseteq Z$, Lemma~\ref{lem:surplus-two-common} implies that $|A_a\cap A_b|\le2$.

Let $s\in A_a\cap A_b$. We show that every edge of $G[P]$ is incident with $s$. Suppose, to the contrary, that $G[P]$ has an edge $pq$ not incident with $s$. Let $H_1=G[I\cup P]$. Since $G$ is bicritical, $G-s-p$ and $G-s-q$ have perfect matchings $F_p$ and $F_q$, respectively. Since $I$ is stable and $N_G(I)=P$, $F_p$ matches each vertex of $I$ to a distinct vertex of $P\setminus\{s,p\}$. As $|P\setminus\{s,p\}|=|I|$, the matching $F_p\cap E(H_1)$ covers every vertex of $H_1-s-p$. Similarly, $F_q\cap E(H_1)$ is a perfect matching of $H_1-s-q$. By Lemma~\ref{lem:even-path}, $H_1-s$ has an even $pq$-path $R$ such that $H_1-s-V(R)$ has a perfect matching $M_0$. Adding $pq$ to $R$ gives an odd cycle. Since $R$ lies in $H_1-s$ and $a,u,v,b$ lie outside $H_1$, the cycles $R+pq$ and $sauvbs$ are vertex-disjoint.

Since $H$ is factor-critical, $H-s$ has a perfect matching $F$. Since $I$ is stable and $Z=N_H(I)$, $F$ matches each vertex of $I$ to a distinct vertex of $Z\setminus\{s\}$. As $s\in Z$ and $|Z|=|I|+1$, every vertex of $Z\setminus\{s\}$ is matched to a vertex of $I$. Thus $M_H=F\cap E(H-(I\cup Z))$ is a perfect matching of $H-(I\cup Z)$. Since $P=Z\cup\{g\}$, the vertices outside $H_1$ that do not lie on the five-cycle $sauvbs$ are precisely the vertices of $H-(I\cup Z)$. Hence $M_0\cup M_H$ is a perfect matching of $G-V(R)-\{s,a,u,v,b\}$. Since $R+pq$ and $sauvbs$ are vertex-disjoint odd cycles, this perfect matching contradicts Theorem~\ref{thm:solid-char}(ii). Thus every edge of $G[P]$ is incident with $s$.

Since $P=Z\cup\{g\}$, every edge joining $g$ to a vertex of $Z$ belongs to $G[P]$. If $A_a\cap A_b=\{s,t\}$, then every edge of $G[P]$ must be incident with $s$ and also with $t$. Thus the only possible edge of $G[P]$ is $st$, and $g$ has no neighbour in $Z$. Since $A_a\cup A_b\subseteq Z$, the formula for $\ell$ gives $\ell=2$. If $A_a\cap A_b=\{s\}$, every edge of $G[P]$ is incident with $s$, so $s$ is the only possible neighbour of $g$ in $Z$. Hence $\ell\le 1+1=2$.
\end{proof}

We next consider the remaining two cases for a thin edge incident with a cubic vertex.

\begin{lemma}\label{lem:thin-nontriangle}
Let $e=uv$ be a thin edge of a simple solid brick $G$ of order at least six, with $u$ cubic in $G$. Let $G_1$ be the retract of $G-e$, and let $\ell$ be the number of edges deleted from $G_1$ to obtain its underlying simple graph $G'$.
\begin{enumerate}[(i)]
\item If $d_G(v) \ge 4$, then $G_1$ is obtained from $G - e$ by bicontracting $u$, and $\ell \le 1$.
\item If $v$ is cubic in $G$ and $e$ lies in no triangle, then $G_1$ is obtained from $G - e$ by bicontracting $u$ and then $v$, and $\ell \le 3$.
\end{enumerate}
\end{lemma}

\begin{proof}[Proof of~\textup{(i)}]
Suppose that $d_G(v)\ge4$, and let $a$ and $b$ be the two neighbours of $u$ in $G-e$. Every perfect matching of $G-e$ contains $ua$ or $ub$. Since $G-e$ is matching covered, $ab\notin E(G)$. By Theorem~\ref{thm:brick-char}, $G$ has minimum degree at least three. Bicontracting $u$ gives a vertex $w$ of degree $d_G(a)+d_G(b)-2\ge4$. Since parallel edges are retained, the degrees of all vertices outside $\{a,u,b\}$ are unchanged by the bicontraction. In particular, $v$ has degree $d_G(v)-1\ge3$, so no vertex of degree two remains. Thus bicontracting $u$ gives $G_1$.

Suppose that $a$ and $b$ have two distinct common neighbours $q,s$ other than $u$. Since $e$ is thin, $G_1$ is a brick and hence is bicritical by Theorem~\ref{thm:brick-char}. Let $M$ be a perfect matching of $G_1-q-s$, and let $wr$ be the edge of $M$ incident with $w$. In $G$, the vertex $r$ is adjacent to $a$ or $b$, and $M\setminus\{wr\}$ is a perfect matching of $G-\{a,b,u,q,s,r\}$. Since $u,q,s$ are three common neighbours of $a$ and $b$, this contradicts Lemma~\ref{lem:three-common}. Thus $a$ and $b$ have at most one common neighbour other than $u$. Since $G$ is simple, only the two edges from $a$ and $b$ to such a neighbour can become parallel when $u$ is bicontracted. Hence $\ell\le1$.
\end{proof}

\begin{proof}[Proof of~\textup{(ii)}]
Suppose that $v$ is cubic and that $e$ lies in no triangle. Let $a,b$ be the neighbours of $u$ in $G-e$ and $c,d$ the neighbours of $v$ in $G-e$. Since $e$ lies in no triangle, the paths $P_1=aub$ and $P_2=cvd$ are vertex-disjoint. Every perfect matching of $G-e$ matches $u$ to $a$ or $b$ and $v$ to $c$ or $d$. Since $G-e$ is matching covered, neither $ab$ nor $cd$ is an edge of $G$. Let $G_u$ be obtained from $G-e$ by bicontracting $u$, and denote the contraction vertex by $w_1$. In $G_u$, the neighbours of $v$ are still $c$ and $d$. Bicontract $v$ and denote the resulting vertex by $w_2$. The degrees of $w_1$ and $w_2$ are $d_G(a)+d_G(b)-2$ and $d_G(c)+d_G(d)-2$, respectively. Both are at least four by Theorem~\ref{thm:brick-char}. Every vertex outside the two paths retains its degree in $G$, so the resulting graph has no vertex of degree two and is $G_1$.

We show that if $q,s$ are distinct common neighbours of $a,b$ outside $P_1$, then $\{q,s\}=\{c,d\}$. Suppose otherwise. The graph $G_u-q-s$ has no perfect matching. Indeed, if $M$ were a perfect matching of $G_u-q-s$ and $w_1r$ were its edge at $w_1$, then $r$ would be adjacent in $G$ to $a$ or $b$, and $M\setminus\{w_1r\}$ would be a perfect matching of $G-\{a,b,u,q,s,r\}$. This is impossible by Lemma~\ref{lem:three-common}, since $u,q,s$ are common neighbours of $a$ and $b$.

On the other hand, since $e$ is thin, $G_1$ is a brick and hence is bicritical by Theorem~\ref{thm:brick-char}. If $q$ and $s$ both lie outside $P_2$, let $M'$ be a perfect matching of $G_1-q-s$. We may name $c$ and $d$ so that the edge of $M'$ incident with $w_2$ has endvertex $c$ in $G_u$. Then $M'\cup\{vd\}$ is a perfect matching of $G_u-q-s$. If one of $q,s$ lies on $P_2$, it is $c$ or $d$, since $v$ is adjacent to neither $a$ nor $b$. As $\{q,s\}\ne\{c,d\}$, we may name the vertices so that $q=c$ and $s$ lies outside $P_2$. A perfect matching of $G_1-w_2-s$, together with $vd$, is then a perfect matching of $G_u-q-s$. In either case we obtain a perfect matching of $G_u-q-s$, a contradiction. Thus the only possible pair of distinct common neighbours of $a,b$ outside $P_1$ is $\{c,d\}$. Interchanging $u$ and $v$, the only possible pair of distinct common neighbours of $c,d$ outside $P_2$ is $\{a,b\}$.

Set $A_1=\{a,b\}$, $A_2=\{c,d\}$ and $R=V(G)\setminus(V(P_1)\cup V(P_2))$. For $i=1,2$, let $m_i$ count the common neighbours in $R$ of the two vertices of $A_i$, and let $f$ be the number of edges between $A_1$ and $A_2$ in $G$. Each common neighbour counted by $m_i$ is joined to $w_i$ by two edges in $G_1$, of which one is deleted in forming $G'$. The $f$ edges between $A_1$ and $A_2$ all join $w_1$ to $w_2$ in $G_1$, and one is retained if $f>0$. All edges with both endvertices in $R$ are unchanged. Hence
\[
\ell=m_1+m_2+\max\{f-1,0\}.
\]
Since $R$ is disjoint from both $A_1$ and $A_2$, it contains at most one common neighbour of $a,b$ and at most one of $c,d$. Thus $m_1,m_2\le1$. If $f\le2$, then $\ell\le1+1+1=3$. If $f\ge3$, some vertex of $A_2$ is adjacent to both $a$ and $b$, and some vertex of $A_1$ is adjacent to both $c$ and $d$. A further common neighbour of $a,b$ in $R$ would give a pair different from $\{c,d\}$. Thus $m_1=0$, and likewise $m_2=0$. Since $G$ is simple and $|A_1|=|A_2|=2$, we have $f\le4$, and hence $\ell=f-1\le3$.
\end{proof}

\subsection{Maximal barriers after deleting a removable edge}\label{subsec:choosing}

In this subsection, we present some results on barriers that we shall use in Subsection~\ref{subsec:no-thin-cubic}. Let $G$ be a simple solid brick of order at least six with a cubic vertex, and suppose that no thin edge of $G$ has a cubic endvertex. A barrier is \emph{maximal} if no other barrier of the same graph properly contains it.

\begin{theorem}[\cite{CLM2018}]\label{thm:barrier-props}
Let $B$ be a barrier of a matching covered graph $G$. Then the following statements hold.
\begin{enumerate}[(i)]
\item $B$ is a stable set of $G$.
\item For every odd component $H$ of $G - B$, the cut $\partial_G(V(H))$ is tight.
\end{enumerate}
\end{theorem}

\begin{theorem}[\cite{CLM2002I,Lovasz1972}]\label{thm:max-barrier}
Let $B$ be a maximal barrier of a matching covered graph $G$. Then every component of $G - B$ is factor-critical.
\end{theorem}

\begin{theorem}[\cite{CLM2006}]\label{thm:binv-barrier}
Let $e$ be a $b$-invariant edge of a brick $G$, and set $H = G - e$. For every nonempty barrier $B$ of $H$, the graph $H - B$ consists of $|B| - 1$ isolated vertices and one nontrivial component.
\end{theorem}

The following theorem gives a characterization of thin edges in bricks.

\begin{theorem}[\cite{CLM2006,LM2024}]\label{thm:thin-char}
Let $e$ be a $b$-invariant edge of a brick $G$, and set $H = G - e$. Then $e$ is not thin if and only if $H$ has a nonempty barrier $B$ such that $H - B$ has an isolated vertex $x$ with $d_H(x) \ge 3$.
\end{theorem}

\begin{lemma}\label{lem:not-thin-max}
Let $e$ be a removable edge of a solid brick $G$, and set $H = G - e$. If $e$ is not thin, then $H$ has a nontrivial maximal barrier $B$ such that $H - B$ has an isolated vertex $x$ with $d_H(x) \ge 3$.
\end{lemma}

\begin{proof}
By Theorem~\ref{thm:solid-rem}, $e$ is $b$-invariant. Suppose that $e$ is not thin. By Theorem~\ref{thm:thin-char}, $H$ has a nonempty barrier $B'$ such that $H - B'$ has an isolated vertex $x$ with $d_H(x) \ge 3$. Let $B$ be a maximal barrier of $H$ containing $B'$. By Theorem~\ref{thm:brick-char}, $G$ is $3$-connected, so $x$ has at least three distinct neighbours in $G$. Since $H = G - e$, $x$ has at least two distinct neighbours in $H$. As $x$ is isolated in $H - B'$, $N_H(x) \subseteq B'$, and hence $|B| \ge |B'| \ge 2$. Thus $B$ is nontrivial. By Theorem~\ref{thm:barrier-props}(i), $B$ is a stable set of $H$. Since the vertex $x$ has a neighbour in $B' \subseteq B$, $x \notin B$. Since $x \notin B$ and $N_H(x) \subseteq B$, $x$ is isolated in $H - B$.
\end{proof}

\begin{theorem}[\cite{CLM2012}]\label{thm:cubic-rem}
Let $G$ be a solid brick of order at least six, and let $v$ be a vertex of $G$. Then at most two edges incident with $v$ are nonremovable in $G$.
\end{theorem}

Let $e$ be a $b$-invariant edge of a brick $G$. Since $e$ is $b$-invariant, $G$ and $G - e$ have the same number of bricks in their tight cut decompositions. Since $G$ is itself a brick, $G - e$ has exactly one brick in a tight cut decomposition. If $G - e$ has exactly two nontrivial maximal barriers, the \emph{rank} of $e$ is one more than the order of the unique brick of $G - e$. Otherwise, the \emph{rank} of $e$ is the order of the unique brick of $G - e$. The rank argument originates in~\cite{CLM2006}; the version below is established in the proof of Theorem~17.16 in \emph{Perfect Matchings}.

\begin{theorem}[\cite{LM2024}]\label{thm:rank-inc}
Let $e$ be a $b$-invariant edge of a brick $G$, and let $B$ be a nontrivial maximal barrier of $G - e$. If $s$ is an isolated vertex of $(G - e) - B$ and has degree at least three in $G - e$, then $G$ has a $b$-invariant edge incident with $s$ whose rank is greater than the rank of $e$.
\end{theorem}

We use Theorems~\ref{thm:cubic-rem} and~\ref{thm:rank-inc} in the proof of the following lemma.

\begin{lemma}\label{lem:choose-e-B}
Let $G$ be a simple solid brick of order at least six with a cubic vertex. Suppose that no thin edge of $G$ is incident with a cubic vertex. Then $G$ has a removable edge $e = uv$ and a nontrivial maximal barrier $B$ of $G - e$ with the following properties.
\begin{enumerate}[(i)]
\item The vertex $u$ is cubic in $G$, and $u$ and $v$ are isolated in $(G - e) - B$.
\item Every other isolated vertex of $(G - e) - B$ has degree at least four in $G$.
\end{enumerate}
\end{lemma}

\begin{proof}
By Theorem~\ref{thm:cubic-rem}, at most two of the three edges incident with a cubic vertex of $G$ are nonremovable. Since $G$ has a cubic vertex, it has a removable edge with a cubic endvertex. By Theorem~\ref{thm:solid-rem}, every removable edge of $G$ is $b$-invariant. Among the removable edges of $G$ with a cubic endvertex, choose an edge $e=uv$ of maximum rank, with $u$ cubic. Let $H=G-e$. Since no thin edge of $G$ has a cubic endvertex, $e$ is not thin. By Lemma~\ref{lem:not-thin-max}, there is a nontrivial maximal barrier $B$ of $H$ such that $H-B$ has an isolated vertex $x$ with $d_H(x)\ge3$. Let $I$ be the set of isolated vertices of $H-B$. Since $H$ is simple and $x$ is isolated in $H-B$, the vertex $x$ has at least three distinct neighbours in $B$. Thus $|B|\ge3$. By Theorem~\ref{thm:binv-barrier}, $|I|=|B|-1\ge2$.

Let $J=I\setminus\{u,v\}$. Suppose that some vertex $s\in J$ is cubic in $G$. Since $s$ is not an endvertex of $e$, we have $d_H(s)=d_G(s)=3$. The vertex $s$ is isolated in $H-B$. By Theorem~\ref{thm:rank-inc}, $G$ has a $b$-invariant edge $f$ incident with $s$ whose rank is greater than the rank of $e$. Since $f$ is removable and its endvertex $s$ is cubic in $G$, the rank of $f$ cannot exceed the rank of $e$, a contradiction. Thus no vertex of $J$ is cubic in $G$. Since $G$ is $3$-connected by Theorem~\ref{thm:brick-char}, its minimum degree is at least three. Therefore every vertex of $J$ has degree at least four in $G$, proving~(ii).

It remains to show that both $u$ and $v$ belong to $I$. Suppose that $I$ contains at most one endvertex of $e$. Then $|J|\ge |I|-1\ge1$. Every vertex of $J$ is isolated in $H-B$. Since $u,v\notin J$, adding $e$ to $H$ does not change the neighbours of any vertex of $J$. Thus $J$ is a stable set of $G$ and $N_G(J)\subseteq B$. Every vertex of $J$ has degree at least four in $G$, so by Lemma~\ref{lem:stable-surplus}, $|N_G(J)|\ge |J|+3$. On the other hand,
\[
|N_G(J)|\le |B|=|I|+1\le |J|+2,
\]
a contradiction. Hence both $u$ and $v$ are isolated in $H-B$, proving~(i).
\end{proof}

We use the following two results on barriers in the proof of Lemma~\ref{lem:barrier-uncovered}.

\begin{lemma}[\cite{CLM2006}]\label{lem:unique-barrier-brick}
Let $e$ be a $b$-invariant edge of a brick $G$, and let $B$ be a nontrivial maximal barrier of $H = G - e$. Let $I$ be the set of isolated vertices of $H - B$. Suppose that both endvertices of $e$ belong to $I$. Then $B$ is the only nontrivial maximal barrier of $H$, and $H/(B \cup I)$ is a brick.
\end{lemma}

The following theorem is a consequence of Tutte's perfect matching theorem~\cite{Tutte1947}.

\begin{theorem}[\cite{CLM2018}]\label{thm:pair-barrier}
Let $G$ be a graph with a perfect matching, and let $u, v$ be distinct vertices of $G$. Then $G - u - v$ has a perfect matching if and only if no barrier of $G$ contains both $u$ and $v$.
\end{theorem}

We return to solid bricks and consider the neighbours of vertices isolated by a barrier.

\begin{lemma}\label{lem:isolated-neighbourhoods}
Let $e=uv$ be a removable edge of a simple solid brick $G$, and let $B$ be a nontrivial maximal barrier of $H=G-e$. Let $I$ be the set of isolated vertices of $H-B$.
Suppose that every vertex of $I\setminus\{u,v\}$ has degree at least four in $G$. Every nonempty set $S\subseteq I$ has at least $|S|+1$ neighbours in $H$, and at least $|S|+3$ if $S\cap\{u,v\}=\emptyset$.
\end{lemma}

\begin{proof}
Since $e$ is removable, $H$ is matching covered, and $e$ is $b$-invariant by Theorem~\ref{thm:solid-rem}. Let $\emptyset\ne S\subseteq I$. Each vertex of $S$ is isolated in $H-B$, so $S$ is stable in $H$ and $N_H(S)\subseteq B$. By Theorem~\ref{thm:binv-barrier}, $H-B$ has a nontrivial component. Its vertices lie outside $S\cup N_H(S)$. Since $H$ is connected, some vertex $b\in N_H(S)$ has a neighbour $w$ outside $S\cup N_H(S)$. A perfect matching of $H$ containing $bw$ matches the vertices of $S$ to distinct vertices of $N_H(S)\setminus\{b\}$. Thus $|N_H(S)|\ge |S|+1$. If $S\cap\{u,v\}=\emptyset$, adding $e$ to $H$ leaves $S$ stable and does not change its neighbours. Since every vertex of $S$ has degree at least four in $G$, Lemma~\ref{lem:stable-surplus} implies that $|N_H(S)|=|N_G(S)|\ge |S|+3$.
\end{proof}

\subsection{Bricks with no thin edge incident with a cubic vertex}\label{subsec:no-thin-cubic}

Throughout this subsection, let $G$ be a simple solid brick of order at least six with no thin edge incident with a cubic vertex. Let $e=uv$ be a removable edge of $G$ with $d_G(u)=3$, and let $B$ be a nontrivial maximal barrier of $H=G-e$. Let $I$ be the set of isolated vertices of $H-B$, and set $H_1=H[I\cup B]$. Assume that $u,v\in I$ and that every vertex of $I\setminus\{u,v\}$ has degree at least four in $G$.

\begin{lemma}\label{lem:barrier-uncovered}
For distinct $p,q\in I$, the graph $H-p-q$ has a perfect matching. Let $M$ be any perfect matching of $H-p-q$. Let $T$ consist of the vertices of $B$ that are matched to a vertex outside $I\cup B$ in $M$. Then $|T|=3$ and $H_1-(T\cup\{u,v\})$ has a perfect matching.
\end{lemma}

\begin{proof}
By Theorem~\ref{thm:solid-rem}, $e$ is $b$-invariant. Since $u,v\in I$, Lemma~\ref{lem:unique-barrier-brick} implies that $B$ is the only nontrivial maximal barrier of $H$. A barrier containing both $p$ and $q$ would be contained in $B$, but $p,q\notin B$. Thus $H-p-q$ has a perfect matching by Theorem~\ref{thm:pair-barrier}. Let $M$ be any perfect matching of $H-p-q$. Each of the $|I|-2$ vertices of $I\setminus\{p,q\}$ is matched to a vertex of $B$. Since $B$ is stable in $H$ and $|B|=|I|+1$ by Theorems~\ref{thm:barrier-props}(i) and~\ref{thm:binv-barrier}, $M$ matches the remaining three vertices of $B$ to vertices outside $I\cup B$. Hence $|T|=3$.

Since all neighbours in $H$ of vertices of $I$ lie in $B$, $N_{H_1}(S)=N_H(S)$ for every $S\subseteq I$. By Lemma~\ref{lem:isolated-neighbourhoods}, $|N_{H_1}(S)|\ge |S|+3$ whenever $\emptyset\ne S\subseteq I\setminus\{u,v\}$. Deleting $T$ leaves at least $|S|$ neighbours of $S$ in $B\setminus T$. Since $|B\setminus T|=|I\setminus\{u,v\}|$, Theorem~\ref{thm:hall} implies that $H_1-(T\cup\{u,v\})$ has a perfect matching.
\end{proof}

Let $p,q$ be distinct vertices of $I$, and let $M$ be a perfect matching of $H-p-q$. Let $T$ consist of the three vertices of $B$ joined by edges of $M$ to vertices outside $I\cup B$. Let $I'$ consist of the vertices $r\in I$ for which $H_1-T$ has a matching that covers every vertex of $B\setminus T$ but does not cover $r$.

\begin{lemma}\label{lem:two-classes}
The vertices $u,v$ belong to $I'$, and $N_{H_1}(I')$ contains $T$ and has $|I'|+1$ vertices. The set $I'$ has a partition into two nonempty classes $C_1,C_2$ with the following properties.
\begin{enumerate}[(i)]
\item For distinct $r,s\in I'$, the graph $H_1-(T\cup\{r,s\})$ has a perfect matching if and only if $r$ and $s$ belong to different classes.
\item No vertex of $B\setminus T$ has a neighbour in $C_1$ and a neighbour in $C_2$.
\end{enumerate}
\end{lemma}

\begin{proof}
By Lemma~\ref{lem:barrier-uncovered}, $H_1-(T\cup\{u,v\})$ has a perfect matching $M_{u,v}$. Since $M_{u,v}$ covers every vertex of $B\setminus T$ but covers neither $u$ nor $v$, we have $u,v\in I'$.
By Lemma~\ref{lem:bip-tight-set} and the definition of $I'$, there is a set $Z\subseteq B\setminus T$ with $N_{H_1-T}(Z)=I\setminus I'$ and $|Z|=|I\setminus I'|$. Set $P_T=B\setminus Z$. No vertex of $I'$ has a neighbour in $Z$, so $N_{H_1}(I')\subseteq P_T$. Since $|B|=|I|+1$, we have $|P_T|=|B|-|Z|=|I'|+1$. Since $N_{H_1}(I')=N_H(I')$, Lemma~\ref{lem:isolated-neighbourhoods} implies that $|N_{H_1}(I')|\ge |I'|+1$. Hence $N_{H_1}(I')=P_T\supseteq T$.

Since $|B\setminus T|=|I|-2$, every matching of $H_1-T$ that covers every vertex of $B\setminus T$ leaves exactly two vertices of $I$ uncovered. Thus $r\in I'$ if and only if $H_1-(T\cup\{r,s\})$ has a perfect matching for some $s\in I\setminus\{r\}$. By Lemma~\ref{lem:bip-classes}, $I'$ therefore has a partition into $k$ nonempty classes. Two distinct vertices $r,s\in I'$ belong to different classes if and only if $H_1-(T\cup\{r,s\})$ has a perfect matching. Since $H_1-(T\cup\{u,v\})$ has a perfect matching, $u$ and $v$ lie in different classes. We next show that $k=2$.

Let $H'=H_1[I'\cup(P_T\setminus T)]$. Since $N_{H_1-T}(Z)=I\setminus I'$ and $|Z|=|I\setminus I'|$, any matching that covers every vertex of $Z$ in $H_1-T$ matches $Z$ to all vertices of $I\setminus I'$. In particular, the edges of $M_{u,v}$ incident with $Z$ form a perfect matching $M_Z$ of $H_1[Z\cup(I\setminus I')]$. For distinct $r,s\in I'$, every perfect matching of $H_1-(T\cup\{r,s\})$ thus restricts to a perfect matching of $H'-r-s$. Conversely, adding $M_Z$ to any perfect matching of $H'-r-s$ gives a perfect matching of $H_1-(T\cup\{r,s\})$.

For each class $C$, let $D_C$ consist of the vertices of $P_T\setminus T$ whose neighbours in $I'$ all belong to $C$, and set $H_C=H_1[C\cup D_C]$. Let $r$ be any vertex of $C$ and let $s$ belong to another class. Then $H'-r-s$ has a perfect matching $M_{r,s}$. Since $M_{r,s}$ matches every vertex of $D_C$ to a distinct vertex of $C\setminus\{r\}$, we have $|D_C|\le |C|-1$.
In $H'-r$, $M_{r,s}$ covers every vertex of $P_T\setminus T$. For $x\in I'\setminus\{r\}$, the parts of $H'-r-x$ have equal size. Hence $H'-r-x$ has a matching that covers every vertex of $P_T\setminus T$ if and only if it has a perfect matching, that is, if and only if $x\notin C$. By Lemma~\ref{lem:bip-tight-set} applied to $H'-r$, there is a set $Z_C\subseteq P_T\setminus T$ with $N_{H'-r}(Z_C)=C\setminus\{r\}$ and $|Z_C|=|C|-1$. Since $r\in C$, every neighbour in $I'$ of a vertex of $Z_C$ belongs to $C$. It follows that $Z_C\subseteq D_C$ and $|D_C|=|C|-1$. Hence, for every $r\in C$, the edges of $M_{r,s}$ incident with $D_C$ form a perfect matching of $H_C-r$.

Each vertex of $D_C$ has a neighbour in $I'$ since $P_T=N_{H_1}(I')$. By definition, all its neighbours in $I'$ lie in $C$, so the sets $D_C$ are pairwise disjoint. Let $K$ consist of one vertex $w_C$ for each class $C$, and set $W_1=P_T\setminus\bigcup_C D_C$. Define a simple bipartite graph $G_1$ with bipartition $(K,W_1)$ by joining $w_C$ to $b_0\in W_1$ if and only if $b_0$ has a neighbour in $C$. Let $u^*,v^*$ correspond to the classes containing $u,v$, respectively. Since $\sum_C|D_C|=|I'|-k$ and $|P_T|=|I'|+1$, we have $|W_1|=k+1$. Since no $D_C$ meets $T$, we have $T\subseteq W_1$ and $|W_1\setminus T|=k-2$.

For distinct classes $C',C''$, take $r\in C'$, $s\in C''$ and a perfect matching $M_1$ of $H'-r-s$. For each class $C$, the edges of $M_1$ incident with $D_C$ cover all but one vertex of $C$. In $C'$ and $C''$ the exceptions are $r$ and $s$, respectively. In every other class, $M_1$ matches the remaining vertex to a vertex of $W_1\setminus T$. Thus the edges of $M_1$ joining $I'$ to $W_1\setminus T$ give a perfect matching of $G_1-(T\cup\{w_{C'},w_{C''}\})$.

Let $a,b,c$ be the vertices of $T$ in any order. Let $P_1$ be a $u^*v^*$-path and $P_2$ an $ab$-path in $G_1-c$, with $V(P_1)\cap V(P_2)=\emptyset$. We show that $G_1-c-V(P_1)-V(P_2)$ has no perfect matching. Suppose it has a perfect matching $M_0$.
For each edge $w_Cb_0$ of $P_1$, $P_2$ or $M_0$, select an edge of $H_1$ joining $b_0$ to a vertex of $C$. If $w_C$ is internal to either path, let $r_C,s_C$ be the endvertices in $C$ of the two selected edges at $w_C$. If $w_C$ is an endvertex of $P_1$, let $s_C$ be the endvertex in $C$ of the selected edge at $w_C$; take $r_C=u$ at $u^*$ and $r_C=v$ at $v^*$. Both $H_C-r_C$ and $H_C-s_C$ have perfect matchings. By Lemma~\ref{lem:even-path}, $H_C$ has an even $r_Cs_C$-path $R_C$ such that $H_C-V(R_C)$ has a perfect matching $M_C$. When $r_C=s_C$, the path $R_C$ consists of that vertex alone.
Replacing each $w_C$ on $P_1$ or $P_2$ by $R_C$ and using the selected edges of $H_1$ gives a $uv$-path $Q_1$ and an $ab$-path $Q_2$ in $H_1-c$. Since the sets $C\cup D_C$ are pairwise disjoint, $Q_1$ and $Q_2$ are vertex-disjoint. Since $u,v\in I$ and $a,b\in B$, both paths have even length. For each edge $w_Cb_0$ of $M_0$, let $r_Cb_0$ be its selected edge in $H_1$ and take a perfect matching $M_C$ of $H_C-r_C$. The selected edges corresponding to $M_0$, together with $M_Z$ and the matchings $M_C$ for all classes $C$, form a perfect matching $M_0'$ of $H_1-c-V(Q_1)-V(Q_2)$.

Let $Y=V(H)\setminus(I\cup B)$ and $H_2=H[Y]$. Let $ax,by,cz$ be the edges of $M$ joining $a,b,c$, respectively, to $Y$. Since $T=\{a,b,c\}$, the restriction of $M$ to $H_2$ is a perfect matching $M_Y$ of $H_2-\{x,y,z\}$. By Theorem~\ref{thm:binv-barrier}, $H_2$ is the unique nontrivial component of $H-B$. Since $B$ is maximal, $H_2$ is factor-critical by Theorem~\ref{thm:max-barrier}. Let $M_Y'$ be a perfect matching of $H_2-z$. The vertices $x,y$ are covered by $M_Y'$ but not by $M_Y$; every other vertex of $H_2-z$ is covered by both. Hence the subgraph induced by $M_Y\triangle M_Y'$ contains an $xy$-path $P_Y$ whose edges alternate between the two matchings. Since both end edges belong to $M_Y'$, $P_Y$ has odd length and $M_Y'\setminus E(P_Y)$ is a perfect matching of $H_2-z-V(P_Y)$.
The edge $uv$ closes the even path $Q_1$ to an odd cycle. Joining $Q_2$ and $P_Y$ by $ax$ and $by$ gives a second odd cycle disjoint from the first. Deleting both cycles from $G$ leaves a graph with perfect matching $M_0'\cup(M_Y'\setminus E(P_Y))\cup\{cz\}$. Since $G$ is solid, this contradicts Theorem~\ref{thm:solid-char}(ii).

It follows that each $w\in K\setminus\{u^*,v^*\}$ has at most one neighbour in $T$. Suppose that $w$ has two neighbours $a,b\in T$, and let $c$ be the third vertex of $T$. We have proved that deleting either $u^*$ or $v^*$ from $G_1-(T\cup\{w\})$ leaves a graph with a perfect matching. By Lemma~\ref{lem:even-path}, $G_1-(T\cup\{w\})$ contains a $u^*v^*$-path $P_1$ whose deletion leaves a graph with a perfect matching. In $G_1-c$, deleting $P_1$ and the disjoint path $awb$ leaves $G_1-(T\cup\{w\})-V(P_1)$, which has a perfect matching. This contradicts the conclusion for $a,b,c$.

Suppose that $k\ge 3$. Let $S$ be a nonempty subset of $K\setminus\{u^*,v^*\}$, and let $\widehat S$ be the union of the classes $C$ for which $w_C\in S$. Since $\widehat S\subseteq I\setminus\{u,v\}$, Lemma~\ref{lem:isolated-neighbourhoods} implies that $|N_{H_1}(\widehat S)|\ge |\widehat S|+3$. Every neighbour of $\widehat S$ lies in $P_T$. A vertex of $D_C$ can be such a neighbour only if $w_C\in S$, and every neighbour in $W_1$ belongs to $N_{G_1}(S)$. Since $\sum_{w_C\in S}|D_C|=|\widehat S|-|S|$, it follows that
\begin{equation}\label{eq:G1-surplus}
|N_{G_1}(S)|\ge |N_{H_1}(\widehat S)|-(|\widehat S|-|S|)\ge |S|+3.
\end{equation}

In $G_1$, identify $a$ and $b$ to a vertex $h$ and delete all but one edge between each pair of adjacent vertices. Add any missing edges between $\{u^*,v^*\}$ and $\{h,c\}$. The resulting simple bipartite graph $G_2$ has parts $K$ and $(W_1\setminus\{a,b\})\cup\{h\}$, each of size $k$. To see that $G_2$ is a brace, let $S\subseteq K$ with $1\le |S|\le k-2$. If $S$ contains neither $u^*$ nor $v^*$, identifying $a$ and $b$ reduces the number of neighbours of $S$ by at most one. By~\eqref{eq:G1-surplus}, $|N_{G_2}(S)|\ge |S|+2$. If $S$ contains $u^*$ or $v^*$, both $h$ and $c$ are neighbours of $S$. Select two distinct vertices $w_1,w_2\in K\setminus S$. A perfect matching of $G_1-(T\cup\{w_1,w_2\})$ matches the vertices of $S$ to $|S|$ distinct vertices of $W_1\setminus T$. All $|S|$ neighbours lie outside $\{h,c\}$ in $G_2$. Thus $|N_{G_2}(S)|\ge |S|+2$ in both cases, and $G_2$ is a brace by Theorem~\ref{thm:brace-char}.

Every vertex $w\in K\setminus\{u^*,v^*\}$ has degree at least four in $G_1$ by~\eqref{eq:G1-surplus} with $S=\{w\}$. Since $w$ has at most one neighbour in $T$, identifying $a$ and $b$ does not change its degree. The inequality $|N_{G_2}(S)|\ge |S|+2$ for singletons gives $d_{G_2}(u^*),d_{G_2}(v^*)\ge 3$. Counting the edges of $G_2$ at their endvertices in $K$, we obtain
\[
|E(G_2)|\ge 4(k-2)+6=4k-2>2|V(G_2)|-4.
\]
The vertices $u^*,h,v^*,c$ occur in this order on a four-cycle of $G_2$. By Theorem~\ref{thm:dense-brace-cross}, $G_2$ has a $u^*v^*$-path $P_1$ and an $hc$-path $P_2$ that are vertex-disjoint, and $G_2-V(P_1)-V(P_2)$ has a perfect matching $M_2$. Every edge added between $\{u^*,v^*\}$ and $\{h,c\}$ joins the two paths, so none belongs to either path or to $M_2$. Let $ht$ be the edge of $P_2$ incident with $h$. Then $st\in E(G_1)$ for some $s\in\{a,b\}$. Let $s'$ be the other vertex of $\{a,b\}$. Replacing $ht$ by $st$ and $h$ by $s$ in $P_2$ gives an $sc$-path $P_2'$ in $G_1-s'$. Neither $P_1$ nor $M_2$ uses $h$. Thus $P_1$ and $P_2'$ are vertex-disjoint, and $M_2$ is a perfect matching of $G_1-s'-V(P_1)-V(P_2')$. This contradicts the conclusion for the ordering $s,c,s'$ of $T$.

We conclude that $k=2$, so the two classes $C_1,C_2$ satisfy (i). Since $|W_1\setminus T|=k-2=0$, every vertex of $B\setminus T$ belongs to $Z$, $D_{C_1}$ or $D_{C_2}$. No vertex of $Z$ has a neighbour in $I'$, and every neighbour in $I'$ of a vertex of $D_{C_i}$ belongs to $C_i$ for $i=1,2$. Thus no vertex of $B\setminus T$ has a neighbour in both classes, proving (ii).
\end{proof}

We now show that $H-B$ has exactly three isolated vertices.

\begin{theorem}\label{thm:exact-three-isolated}
Let $G$ be a simple solid brick of order at least six in which no thin edge has a cubic endvertex.
Let $e=uv$ be a removable edge of $G$ with $d_G(u)=3$, and set $H=G-e$.
Let $B$ be a nontrivial maximal barrier of $H$, and let $I$ be the set of isolated vertices of $H-B$.
Suppose that $u,v\in I$ and that $d_G(w)\ge 4$ for every $w\in I\setminus\{u,v\}$. Then the following statements hold.
\begin{enumerate}[(i)]
\item $I = \{u, v, x\}$ for some $x \notin \{u, v\}$, $N_H(x) = B$, and $N_H(u)$ and $N_H(v)$ partition $B$ into two disjoint pairs.
\item Every vertex outside $I \cup B$ has at most two neighbours in $B$, and at most two vertices outside $I \cup B$ have two neighbours in $B$.
\end{enumerate}
\end{theorem}

\begin{proof}
Set $X=I\cup B$, $Y=V(H)\setminus X$, $H_1=H[X]$ and $H_2=H[Y]$. By Theorem~\ref{thm:solid-rem}, $e$ is $b$-invariant. By Theorem~\ref{thm:binv-barrier}, $|B|=|I|+1$ and $H_2$ is the unique nontrivial component of $H-B$. Since $B$ is maximal, $H_2$ is factor-critical by Theorem~\ref{thm:max-barrier}. For any distinct $r,s\in I$, the graph $H-r-s$ has a perfect matching by Lemma~\ref{lem:barrier-uncovered}.

\noindent\textbf{Claim 1.} \emph{$|I| \in \{2, 3\}$.}

\smallskip\noindent\emph{Proof of Claim 1.} Let $O = I \setminus \{u, v\}$. Since $u, v \in I$, we have $|I| \ge 2$; suppose for a contradiction that $|O| \ge 2$. Since every neighbour in $H$ of a vertex of $I$ lies in $B$, $N_{H_1}(S)=N_H(S)$ for every $S\subseteq I$. By Lemma~\ref{lem:isolated-neighbourhoods} and the inclusion $N_{H_1}(O)\subseteq B$, we have $|O| + 3 \le |N_{H_1}(O)| \le |B| = |O| + 3$, so $|N_{H_1}(O)| = |O| + 3$. Choose a subset $L \subseteq O$ of minimum cardinality subject to $|L| \ge 2$ and $|N_{H_1}(L)| = |L| + 3$, and pick two distinct vertices $s, t \in L$.

Let $M$ be a perfect matching of $H-s-t$, and let $T$ consist of the vertices of $B$ that $M$ matches to $Y$. By Lemma~\ref{lem:barrier-uncovered}, $|T|=3$. Let $I'$ consist of the vertices of $I$ that can be left uncovered by a matching of $H_1-T$ that covers every vertex of $B\setminus T$. Since $M\cap E(H_1)$ is a perfect matching of $H_1-(T\cup\{s,t\})$, we have $s,t\in I'$. By Lemma~\ref{lem:two-classes}, $|N_{H_1}(I')|=|I'|+1$ and $s,t$ lie in different classes. Denote the class containing $s$ by $C_1$ and the class containing $t$ by $C_2$.

Since $s, t \in L \cap I' \subseteq O$, Lemma~\ref{lem:isolated-neighbourhoods} implies that $|N_{H_1}(L \cap I')| \ge |L \cap I'| + 3$ and $|N_{H_1}(L \cup I')| \ge |L \cup I'| + 1$. On the other hand,
\begin{align*}
|L \cap I'| + |L \cup I'| + 4 &\le |N_{H_1}(L \cap I')| + |N_{H_1}(L \cup I')| \\
&\le |N_{H_1}(L)| + |N_{H_1}(I')| = |L| + |I'| + 4 = |L \cap I'| + |L \cup I'| + 4,
\end{align*}
so $|N_{H_1}(L \cap I')| = |L \cap I'| + 3$. By the minimality of $|L|$, we have $L \subseteq I'$. Let $L_1 = L \cap C_1$ and $L_2 = L \cap C_2$. Both $L_1$ and $L_2$ are nonempty proper subsets of $L$ contained in $O$, so $|N_{H_1}(L_1)| \ge |L_1| + 3$ and $|N_{H_1}(L_2)| \ge |L_2| + 3$ while $|N_{H_1}(L_1) \cap N_{H_1}(L_2)| \le |T| = 3$ by Lemma~\ref{lem:two-classes}(ii). Hence
\begin{align*}
|L| + 3 = |N_{H_1}(L)| &= |N_{H_1}(L_1)| + |N_{H_1}(L_2)| - |N_{H_1}(L_1) \cap N_{H_1}(L_2)| \\
&\ge (|L_1| + 3) + (|L_2| + 3) - 3 = |L| + 3.
\end{align*}
Equality holds throughout, giving $N_{H_1}(L_1) \cap N_{H_1}(L_2) = T$ and $|N_{H_1}(L_i)| = |L_i| + 3$ for $i = 1, 2$. By the minimality of $|L|$, we obtain $L_1 = \{s\}$ and $L_2 = \{t\}$, so $N_{H_1}(s) = T \cup \{d\}$ and $N_{H_1}(t) = T \cup \{d'\}$ for distinct $d, d' \in B \setminus T$.

By Lemma~\ref{lem:barrier-uncovered}, $H_1-(T\cup\{u,v\})$ has a perfect matching $M_0$. By Lemma~\ref{lem:two-classes}(i), $u$ and $v$ lie in different parts of $(C_1, C_2)$. Let $r$ be the vertex of $\{u, v\}$ in $C_1$; then $H_1 - (T \cup \{r, s\})$ has no perfect matching by Lemma~\ref{lem:two-classes}(i). Let $M'$ be a perfect matching of $H-r-s$, and let $T'$ be the three-element subset of $B$ matched by $M'$ into $Y$. Then every vertex of $T'$ has a neighbour in $Y$ and $M' \cap E(H_1)$ is a perfect matching of $H_1 - (T' \cup \{r, s\})$.

If $|O| = 2$, then $O = \{s, t\}$ and $B \setminus T = \{d, d'\}$. Since $H_1 - (T \cup \{r, s\})$ has no perfect matching, $T' \ne T$, so $T'$ contains a vertex $w \in \{d, d'\}$ adjacent to some $y \in Y$. Let $p$ be the other vertex of $\{d, d'\}$, and let $M_y$ be a perfect matching of $H_2 - y$. Then $M_y \cup \{uv, wy\}$ is a perfect matching of $G - (T \cup \{s, t, p\})$, contradicting Lemma~\ref{lem:three-common}.

Assume therefore that $|O| \ge 3$, and let $H_3 = H_1 - (T \cup \{u, v, s, t\})$, which has bipartition $(O \setminus \{s, t\}, B \setminus T)$ with $|B \setminus T| = |O \setminus \{s, t\}| + 2 \ge 3$. Since $d$ and $d'$ are the sole neighbours of $s$ and $t$ in $H_1 - (T \cup \{u, v\})$, we have $sd, td' \in M_0$, so $M_0 \setminus \{sd, td'\}$ is a perfect matching of $H_3 - d - d'$. For any vertex $w \in B \setminus T$ adjacent to some $y \in Y$ and any $p \in \{d, d'\} \setminus \{w\}$, if $H_3 - w - p$ had a perfect matching, then adjoining $uv$, $wy$ and a perfect matching of $H_2 - y$ would give a perfect matching of $G - (T \cup \{s, t, p\})$, contradicting Lemma~\ref{lem:three-common}. Thus $H_3-w-p$ has no perfect matching, whereas $H_3-d-d'$ has one. Hence $w \notin \{d,d'\}$, and by Lemma~\ref{lem:bip-classes}, $d$ and $d'$ belong to different classes for $H_3$. If a matching of $H_3-w$ covered every vertex of $O \setminus \{s,t\}$, it would leave only one further vertex of $B \setminus T$ uncovered. Then $w$ would belong to a class different from that of at least one of $d,d'$, although neither $H_3-w-d$ nor $H_3-w-d'$ has a perfect matching, a contradiction.

By Lemma~\ref{lem:bip-tight-set} applied to $H_3$, there is a subset $S_0 \subseteq O \setminus \{s, t\}$ with $Z_0 = N_{H_3}(S_0)$ satisfying $|Z_0| = |S_0|$ such that $Z_0$ consists of all vertices $w \in B \setminus T$ for which $H_3 - w$ has no matching that covers every vertex of $O \setminus \{s, t\}$. By the preceding paragraph, $T' \setminus T \subseteq Z_0$. Set $U = Z_0 \cup T$. Then $T' \subseteq U$, $N_{H_1}(S_0) \subseteq U$, and $|U \setminus T'| = |S_0|$. Thus $M' \cap E(H_1)$ matches $S_0$ onto $U \setminus T'$, and deleting from $M' \cap E(H_1)$ the edges incident with $S_0$ leaves a perfect matching $M_1$ of $H_1 - (S_0 \cup U \cup \{r, s\})$. Likewise, $N_{H_1 - T}(S_0) = Z_0$ and $|Z_0| = |S_0|$, so the edges of $M_0$ incident with $S_0$ form a perfect matching $M_{S_0}$ of $H_1[S_0 \cup Z_0]$. Then $M_1 \cup M_{S_0}$ is a perfect matching of $H_1 - (T \cup \{r, s\})$, a contradiction. Hence $|O| \le 1$, so $|I| \in \{2, 3\}$.\medskip

By Lemma~\ref{lem:unique-barrier-brick}, $H/X$ is a brick, hence bicritical by Theorem~\ref{thm:brick-char}. Let $w$ be the vertex of $H/X$ obtained by contracting $X$. For each $y \in Y$, let $S_y = N_G(y) \cap B$. Set $B_Y = \bigcup_{y \in Y} S_y$. For any two distinct vertices $y, z \in Y$, since $H/X$ is bicritical, $(H/X) - y - z$ has a perfect matching $M_0$; let $wt$ be the edge of $M_0$ at $w$. Then $t \in Y \setminus \{y, z\}$, $S_t \ne \emptyset$, and $M_0 \setminus \{wt\}$ is a perfect matching of $H_2 - \{y, z, t\}$.

\medskip\noindent\textbf{Claim 2.} \emph{For distinct $y,z\in Y$, let $M_0$ be a perfect matching of $(H/X)-y-z$ with $wt\in M_0$. If $K = \{p, q\} \subseteq B_Y$ is a two-element set such that $G[X \setminus K]$ contains a spanning odd cycle $C$, then $K$ cannot intersect all three of $S_y, S_z, S_t$.}

\smallskip\noindent\emph{Proof of Claim 2.} Suppose to the contrary that $K$ intersects all three of $S_y, S_z, S_t$. Let $H' = G[Y \cup K] = G - V(C)$, which has no fractional perfect matching by Corollary~\ref{cor:odd-cycle-nofpm}. Since $p, q \in B_Y$ are nonadjacent in $G$, $H' - \{p, q\} = H_2$ is connected, nontrivial and factor-critical, and $\{y, z, t\} \subseteq N_{H'}(p) \cup N_{H'}(q)$, Lemma~\ref{lem:nofpm-stable} gives a nonempty stable set $I_0$ of $H_2$ with $|N_{H_2}(I_0)| = |I_0| + 1$ and $\{y, z, t\} \subseteq N_{H_2}(I_0)$. The perfect matching $M_0 \setminus \{wt\}$ of $H_2 - \{y, z, t\}$ would then match $I_0$ into $N_{H_2}(I_0) \setminus \{y, z, t\}$ of size $|I_0| - 2$, a contradiction.\medskip

Suppose first that $|I| = 2$, so $I = \{u, v\}$ and $|B| = 3$. Write $B = \{a, b, c\}$ with $N_H(u) = \{a, b\}$. Any perfect matching of $H - u - v$ matches $B$ into $Y$, so $B_Y = B$. Since $e$ is not thin and $B$ is the unique nontrivial maximal barrier of $H$, Lemma~\ref{lem:not-thin-max} gives $d_H(v) \ge 3$, so $N_H(v) = B$. The only neighbour of $c$ in $X$ is $v$; since $d_G(c) \ge 3$, the vertex $c$ has two distinct neighbours $y, z \in Y$, so $c \in S_y \cap S_z$. Let $wt$ be the edge at $w$ in a perfect matching of $(H/X)-y-z$. Since $X \setminus \{b, c\}$ and $X \setminus \{a, c\}$ induce the triangles $uvau$ and $uvbu$, and $S_t \subseteq \{a, b, c\}$ is nonempty, at least one of $\{b, c\}$ and $\{a, c\}$ meets $S_y, S_z$ and $S_t$, contradicting Claim~2.

Therefore $|I| = 3$, so $I = \{u, v, x\}$ for some $x \notin \{u, v\}$, $|B| = 4$, and $d_G(x) \ge 4$ forces $N_H(x) = B$. Next we show that $d_H(v) = 2$. Suppose instead that $d_H(v) \ge 3$, choose a three-element subset $T \subseteq N_H(v)$, and let $b_0$ be the unique vertex in $B \setminus T$. Since $T \subseteq N_G(v) \cap N_G(x)$ and $uv \in E(G)$, Lemma~\ref{lem:three-common} implies that $G - (T \cup \{v, x, u\}) = G[Y \cup \{b_0\}]$ has no perfect matching. If $b_0$ had a neighbour $y$ in $Y$, the edge $b_0y$ together with a perfect matching of $H_2-y$ would be a perfect matching of $G[Y \cup \{b_0\}]$. Hence $b_0$ has no neighbour in $Y$. If $d_H(v) = 4$, then $b_0$ is arbitrary in $B$, giving $\partial_H(X) = \emptyset$ and contradicting that $H$ is connected. If $d_H(v) = 3$, then $b_0 \notin N_H(v)$, so $b_0$ is isolated in $H - x - u$, contradicting that $H - x - u$ has a perfect matching. Thus $d_H(v) = 2$.

Let $A_u = N_H(u)$ and $A_v = N_H(v)$, each of size two. If $A_u = A_v$, then $A_u$ separates $\{u, v\}$ from $x$ in $G$, contradicting $3$-connectivity. Suppose that $|A_u \cap A_v| = 1$, and write $A_u = \{h, a\}$, $A_v = \{h, b\}$ and $B = \{h, a, b, c\}$. Every perfect matching of $H-x-u$ matches $a$ and $c$ into $Y$; every perfect matching of $H-x-v$ matches $b$ into $Y$. Hence $\{a, b, c\} \subseteq B_Y$. Since $x$ is the unique neighbour of $c$ in $X$ and $d_G(c) \ge 3$, the vertex $c$ has two distinct neighbours $y, z \in Y$; let $wt$ be the edge at $w$ in a perfect matching of $(H/X)-y-z$ and take $p \in S_t$. For distinct $a' \in A_u$ and $b' \in A_v$, the graph $G[X \setminus (B \setminus \{a', b'\})]$ contains the spanning five-cycle $uvb'xa'u$. If $p \in \{a,c\}$, take $K=\{a,c\}$; if $p=b$, take $K=\{b,c\}$; and if $p=h$, take $K=\{h,c\}$. In each case $K \subseteq B_Y$, and $G[X \setminus K]$ contains a spanning five-cycle. Since $c \in S_y \cap S_z$ and $p \in S_t$, the set $K$ meets all three of $S_y,S_z,S_t$, contrary to Claim~2. Hence $A_u \cap A_v = \emptyset$, proving~(i).

For~(ii), write $A_u = \{a_1, a_2\}$ and $A_v = \{b_1, b_2\}$. Every perfect matching of $H-x-u$ matches $A_u$ into $Y$; every perfect matching of $H-x-v$ matches $A_v$ into $Y$. Thus $B_Y=B$, and for all $i, j \in \{1, 2\}$ the set $X \setminus \{a_i, b_j\}$ induces the five-cycle $uvb_{3-j}xa_{3-i}u$. If $|S_y| \ge 3$ for some $y \in Y$, then three vertices of $S_y$ are common neighbours of $x$ and $y$ and the fourth vertex of $B$ is adjacent to $x$, so $G - (B \cup \{x, y\})$ has no perfect matching by Lemma~\ref{lem:three-common}; yet $\{uv\}$ together with a perfect matching of $H_2 - y$ is a perfect matching of $G - (B \cup \{x, y\})$. Thus $|S_y| \le 2$ for every $y \in Y$. Finally, let $y, z \in Y$ be distinct with $|S_y| = |S_z| = 2$. Let $wt$ be the edge at $w$ in a perfect matching of $(H/X)-y-z$ and take $p \in S_t$. By symmetry, assume $p = a_1$. Neither $K_1 = \{a_1, b_1\}$ nor $K_2 = \{a_1, b_2\}$ can meet both $S_y$ and $S_z$. If $a_1 \in S_y$, then both $K_1$ and $K_2$ meet $S_y$, forcing $S_z \subseteq B \setminus (K_1 \cup K_2) = \{a_2\}$, impossible; thus $a_1 \notin S_y$, and symmetrically $a_1 \notin S_z$, so $S_y, S_z \subseteq \{a_2, b_1, b_2\}$. Similarly, neither $S_y$ nor $S_z$ equals $\{b_1,b_2\}$. If $S_y=S_z=\{a_2,b_j\}$ for some $j\in\{1,2\}$, then $K_j$ would meet both $S_y$ and $S_z$. Thus $S_y\ne S_z$. Hence $\{S_y, S_z\} = \{\{a_2, b_1\}, \{a_2, b_2\}\}$, so $|S_y \cap S_z| = 1$ and each of $S_y, S_z$ meets both $A_u$ and $A_v$. Since the four pairs between $A_u$ and $A_v$ decompose into two disjoint pairs $\{a_1, b_1\}, \{a_2, b_2\}$ and $\{a_1, b_2\}, \{a_2, b_1\}$, no three are pairwise intersecting, so at most two vertices of $Y$ have two neighbours in $B$.
\end{proof}

\section{Proofs of the main results}\label{sec:upper-bound}

Here, we will prove our main result, Theorem~\ref{thm:main}. We first introduce a lemma.

\begin{lemma}[\cite{CLM2006}]\label{cor:min-deg4}
Let $G$ be a simple brick of minimum degree at least four. Then $G$ has an edge $e$ such that $G - e$ is a brick.
\end{lemma}

\begin{proof}[\normalfont\bfseries Proof of Theorem~\ref{thm:main}]
Let $G$ be a simple solid brick with $n$ vertices and $m$ edges. We prove the upper bound by induction on $(n,m)$ in lexicographic order.
Since $G$ has a perfect matching, $n$ is even. Since $G$ is $3$-connected by Theorem~\ref{thm:brick-char}, it has minimum degree at least three. Thus $n\ge4$, and if $n=4$, then $G=K_4$ and $m=6=2n-2$.
Suppose that $n\ge6$ and that the bound holds for every simple solid brick of smaller order and for every simple solid brick of order $n$ with fewer than $m$ edges.

Suppose first that $G$ has no cubic vertex. Then every vertex has degree at least four, so $2m\ge4n$.
By Lemma~\ref{cor:min-deg4}, $G$ has an edge $e$ such that $G-e$ is a brick. Since $G-e$ is matching covered, $e$ is removable, and $G-e$ is solid by Theorem~\ref{thm:solid-rem}.
The simple solid brick $G-e$ has $n$ vertices and $m-1$ edges. By the induction hypothesis, $m-1\le2n-2$, so $m\le2n-1$, contrary to $m\ge2n$. Hence $G$ has a cubic vertex.

Suppose next that $G$ has a thin edge $e=uv$ with $d_G(u)=3$. Let $G_1$ be the retract of $G-e$, and let $G'$ be the underlying simple graph of $G_1$. Since $e$ is thin, $G-e$ is matching covered and $G_1$ is a brick. By Theorem~\ref{thm:solid-rem}, $G-e$ is solid. By Lemma~\ref{lem:bicontract-solid}, each bicontraction preserves solidity and yields a matching covered graph. Thus $G_1$ is solid, and $G'$ is a simple solid brick by Lemma~\ref{lem:simple-solid}.
Let $k$ be the number of bicontractions used to obtain $G_1$ from $G-e$, and set $\ell=|E(G_1)|-|E(G')|$. Since $u$ has degree two in $G-e$, we have $k\ge1$.
Suppose that we bicontract a vertex $w$ with neighbours $a$ and $b$. Since $w$ has degree two, every perfect matching contains $wa$ or $wb$ and therefore contains no edge joining $a$ to $b$. Since the graph is matching covered, $a$ and $b$ are not adjacent. Thus bicontracting $w$ reduces the order by two and deletes only $wa$ and $wb$. It follows that $|V(G')|=n-2k<n$ and $|E(G')|=m-1-2k-\ell$. By the induction hypothesis, $|E(G')|\le 2(n-2k)-2$, and hence
\begin{equation}\label{eq:thin-edge-bound}
m=|E(G')|+1+2k+\ell\le 2n-2-(2k-1-\ell).
\end{equation}
If $d_G(v)\ge4$, then $k=1$ and $\ell\le1$ by Lemma~\ref{lem:thin-nontriangle}(i). If $d_G(v)=3$ and $e$ lies in a triangle, then $k=2$ and $\ell\le2$ by Lemma~\ref{lem:thin-triangle}. If $d_G(v)=3$ and $e$ lies in no triangle, then $k=2$ and $\ell\le3$ by Lemma~\ref{lem:thin-nontriangle}(ii). In every case $\ell\le2k-1$, so~\eqref{eq:thin-edge-bound} yields $m\le2n-2$. When both endvertices of $e$ are cubic and $e$ lies in a triangle, the inequality is strict.

It remains to consider the case in which no thin edge of $G$ has a cubic endvertex. By Lemma~\ref{lem:choose-e-B}, we may choose a removable edge $e=uv$ with $d_G(u)=3$ and a nontrivial maximal barrier $B$ of $H=G-e$ such that $u,v$ are isolated in $H-B$ and every other isolated vertex of $H-B$ has degree at least four in $G$. Let $I$ be the set of isolated vertices of $H-B$, set $X=I\cup B$, and let $Y=V(G)\setminus X$.
By Theorem~\ref{thm:solid-rem}, $H$ is solid and $e$ is $b$-invariant. By Theorem~\ref{thm:binv-barrier}, $H-B$ has $|B|-1$ isolated vertices and $H[Y]$ is its only nontrivial component. Since $B$ is a barrier, $H-B$ has $|B|$ odd components, so $H[Y]$ has odd order. Thus $\partial_H(X)=\partial_H(Y)$ is a nontrivial tight cut by Theorem~\ref{thm:barrier-props}(ii). By Lemma~\ref{lem:unique-barrier-brick}, $H/X$ is a brick. Thus $H/X$ is one of the bricks in a tight cut decomposition of $H$, and is solid by Theorem~\ref{thm:solid-bricks}. Since $u,v\in X$, the edge $uv$ disappears when $X$ is contracted, so $G/X=H/X$. By Lemma~\ref{lem:simple-solid}, the underlying simple graph $G'$ of $G/X$ is a solid brick.

By Theorem~\ref{thm:exact-three-isolated}(i), $I=\{u,v,x\}$, $N_H(x)=B$, and $N_H(u),N_H(v)$ partition $B$ into two pairs. Thus $|B|=4$ and $|X|=7$.
Since $B$ is stable in $H$ by Theorem~\ref{thm:barrier-props}(i) and $u,v,x$ are isolated in $H-B$, the only edges of $G[X]$ are $uv$, the four edges from $x$ to $B$, and the two edges from each of $u,v$ to $B$. Contracting $X$ therefore reduces the order by six and deletes nine edges.
No edge of $G$ joins $I$ to $Y$. Thus each vertex $y\in Y$ is joined to the contraction vertex by exactly $|N_G(y)\cap B|$ edges. Since $G[Y]$ is simple, every pair of parallel edges in $G/X$ is incident with the contraction vertex. By Theorem~\ref{thm:exact-three-isolated}(ii), at most two vertices of $Y$ have two neighbours in $B$, and none has more than two. Thus at most two further edges are deleted in passing to $G'$. It follows that $|V(G')|=n-6$ and $m\le |E(G')|+11$. By the induction hypothesis, $m\le 2(n-6)-2+11=2n-3$. This completes the induction.

We now prove that $W_k$, $B_k$ and $D_k$ are simple solid bricks attaining the bound for every even $k\ge4$.
For every even $n\ge4$, let $W$ be the wheel with rim $C_{n-1}$. Deleting the hub leaves the rim; deleting a rim vertex leaves a spanning cycle through the hub and the remaining rim path. Thus deleting any two vertices leaves a spanning path of even order, so $W$ is $3$-connected and bicritical. Every cycle other than the rim contains the hub and meets the rim. By Theorems~\ref{thm:brick-char} and~\ref{thm:solid-char}(ii), $W$ is a solid brick. Its $n-1$ rim edges and $n-1$ spokes give $|E(W)|=2n-2$. In particular, $|E(W_k)|=4k-2$.

Let $H$ be the subgraph of $B_k$ induced by the vertices of its first $i$ four-cycles. For $i=1$, $H=K_4$. Suppose that $H$ is a brick and let $C$ be the next four-cycle. The last four-cycle of $H$ and $C$, together with the edges joining them, form a cube. Since $H$ and the cube are $3$-connected and share four vertices, their union is $3$-connected.
Delete two vertices of the union. If both lie in $H$, take two opposite edges of $C$. If both lie in $C$, match its two remaining vertices to their distinct neighbours in $H$. If one lies in each, the endvertices of the path remaining in $C$ have distinct neighbours in $H$. Match one endvertex to a neighbour not deleted and match the other two vertices of the path to each other. In each case exactly two vertices of $H$ are deleted or already matched. Since $H$ is bicritical, a perfect matching of $H$ minus those two vertices completes the matching. Induction and Theorem~\ref{thm:brick-char} now show that $B_k$ is a brick.
Without the diagonals, $B_k$ is bipartite and can be drawn in a disk with the first four-cycle as its boundary. Two vertex-disjoint odd cycles would use different diagonals. Removing the diagonal from each cycle would leave disjoint paths joining alternating boundary vertices, which is impossible in a disk. Thus $B_k$ is solid by Theorem~\ref{thm:solid-char}(ii). Each additional four-cycle adds four vertices and eight edges, giving $4k-2$ edges on $2k$ vertices.

Let $H$ be the spanning M\"obius ladder of $D_k$. By symmetry, any two vertices of $H$ may be labelled $v_0,v_j$ with $1\le j\le k$. If $j=1$, the rim of $H$ minus $v_0,v_1$ is a spanning path of even order. If $j\ge2$, the edge $v_1v_{k+1}$ joins the two remaining rim paths. For odd $j\ge 3$, both paths have even order. If $j$ is even, match $v_1$ to $v_{k+1}$; the remaining rim vertices fall into intervals of sizes $j-2$, $k-j$ and $k-2$, all even. Thus $H-v_0-v_j$ is connected and has a perfect matching. Since $H$ spans $D_k$, the graph $D_k$ is a brick by Theorem~\ref{thm:brick-char}.
Suppose that $D_k$ has two vertex-disjoint odd cycles. One of them, say $C$, avoids $v_0$ and hence lies in $H$. Since deleting any two opposite rim vertices from $H$ leaves a bipartite ladder, $C$ meets every such pair. Only rim edges and edges from $v_0$ to odd-indexed vertices can remain in $D_k-V(C)$. Thus $D_k-V(C)$ is bipartite, with the even- and odd-indexed vertices as its two parts, contradicting the existence of the second odd cycle. Hence $D_k$ is solid by Theorem~\ref{thm:solid-char}(ii). Its $2k$ rim edges, $k$ edges joining opposite vertices and $k-2$ added edges give $4k-2$ edges on $2k$ vertices.
\end{proof}

\begin{remark}
In fact, we have characterized all simple solid bricks that attain the bound in Theorem~\ref{thm:main}.
The construction starts with $K_4$ and proceeds in two stages.
In the first stage, we replace vertices by paths on three vertices and add edges.
In the second stage, we attach plane braces along four-cycles. Every face of each attached brace is bounded by a four-cycle.
We have also proved that every simple solid brick attaining this bound is Pfaffian. For brevity, we omit the proofs of these two results.
\end{remark}

\begin{proof}[\normalfont\bfseries Proof of Corollary~\ref{cor:no4conn}]
Suppose that $G$ is a solid brick, and let $G'$ be its underlying simple graph. By Lemma~\ref{lem:simple-solid}, $G'$ is a simple solid brick, so $|E(G')| \le 2|V(G')| - 2$ by Theorem~\ref{thm:main}. Thus $G'$ has average degree less than four; since $G'$ is a brick, its minimum degree is at least three, so $G'$ has a cubic vertex and $\kappa(G') \le 3$. For every subset $S \subseteq V(G)$, the graphs $G - S$ and $G' - S$ have the same vertices and the same pairs of adjacent vertices, so $G - S$ is disconnected if and only if $G' - S$ is disconnected; hence $\kappa(G) = \kappa(G') \le 3$.
\end{proof}

\begin{proof}[\normalfont\bfseries Proof of Corollary~\ref{cor:cubic}]
Let $G$ be a simple solid brick of order $n$, and let $c_3(G)$ denote the number of cubic vertices of $G$. Since $G$ is $3$-connected, every vertex of $G$ has degree at least three, so summing $4 - d_G(v)$ over all $v \in V(G)$ and applying Theorem~\ref{thm:main} gives
\[
c_3(G) - \sum_{\substack{v \in V(G)\\ d_G(v) \ge 5}} (d_G(v) - 4) = 4n - 2|E(G)| \ge 4n - 2(2n - 2) = 4.
\]
Since each summand $d_G(v) - 4$ with $d_G(v) \ge 5$ is positive, $c_3(G) \ge 4$, and equality $c_3(G) = 4$ holds if and only if $|E(G)| = 2n - 2$ and $\Delta(G) \le 4$. For example, equality holds when $G=K_4$.
\end{proof}

\end{document}